\documentclass[11pt,a4paper]{amsart}

\usepackage[T1]{fontenc}
\usepackage[utf8]{inputenc}
\usepackage{lmodern}
\usepackage{amssymb}
\usepackage{microtype}
\usepackage{enumitem}
\usepackage[dvipsnames]{xcolor}
\usepackage{tikz}
\usepackage[colorlinks=true,linkcolor=NavyBlue,urlcolor=NavyBlue,citecolor=NavyBlue,
  pdftitle={Local compactness in spaces of open sets and of lower semicontinuous functions},pdfauthor={Kia Keng Giam, Weng Kin Ho},
  pdfsubject={},pdfkeywords={},
  pdfcreator={LaTeX},bookmarksdepth=1]{hyperref}

\usepackage[hmargin=1.3in,vmargin=1.1in]{geometry}
\usepackage{etoolbox}
\makeatletter
\patchcmd{\@maketitle}{\global\topskip42\p@\relax}{\global\topskip12\p@\relax}{}{\GenericWarning{}{title patch 1 failed}}
\patchcmd{\@maketitle}{\dimen@34\p@}{\dimen@20\p@}{}{\GenericWarning{}{title patch 2 failed}}
\expandafter\patchcmd\csname\string\proof\endcsname{\topsep6\p@\@plus6\p@\relax}{\topsep\z@\@plus2\p@\relax}{}{\GenericWarning{}{proof patch failed}}
\renewcommand{\@secnumfont}{\bfseries}
\renewcommand{\section}{\@startsection{section}{1}{\z@}{4ex plus 1ex minus .5ex}{1ex}{\normalfont\large\bfseries}}
\renewcommand{\subsection}{\@startsection{subsection}{2}{\z@}{2ex plus .5ex minus .2ex}{.3ex}{\normalfont\bfseries}}
\makeatother
\newtheoremstyle{plain}{10pt plus 2pt}{4pt plus 1pt}{\itshape}{}{\bfseries}{.}{.5em}{}
\newtheoremstyle{definition}{10pt plus 2pt}{4pt plus 1pt}{\normalfont}{}{\bfseries}{.}{.5em}{}
\AtBeginDocument{%
  \setlength{\abovedisplayskip}{9pt plus 2pt minus 2pt}%
  \setlength{\belowdisplayskip}{9pt plus 2pt minus 2pt}%
  \setlength{\abovedisplayshortskip}{7pt plus 2pt minus 2pt}%
  \setlength{\belowdisplayshortskip}{7pt plus 2pt minus 2pt}}
\setlist{itemsep=0.5ex,topsep=0.6ex,parsep=0pt}
\setlist[itemize,1]{leftmargin=1.8em}
\numberwithin{equation}{section}

\newtheorem{theorem}[equation]{Theorem}
\newtheorem{lemma}[equation]{Lemma}
\newtheorem{proposition}[equation]{Proposition}
\newtheorem{corollary}[equation]{Corollary}
\theoremstyle{definition}
\newtheorem{definition}[equation]{Definition}
\newtheorem{remark}[equation]{Remark}

\newcommand{\Op}{\mathcal O}
\newcommand{\cl}{\operatorname{cl}}
\newcommand{\inn}{\operatorname{int}}
\newcommand{\N}{\mathbb N}
\newcommand{\Q}{\mathbb Q}
\newcommand{\R}{\mathbb R}
\newcommand{\step}[2]{\par\medskip\noindent\textbf{Step #1: #2.}\par\nobreak\noindent\ignorespaces}
\newcommand{\fact}[1]{\parbox{0.8\textwidth}{\raggedright\strut #1\strut}}

\title[Local compactness in spaces of open sets]{Local compactness in spaces of open sets\\ and of lower semicontinuous functions}
\author{Kia Keng Giam}
\address{Temasek Junior College, 22 Bedok South Road, Singapore 469278}
\email{\href{mailto:giamkiakeng@gmail.com}{giamkiakeng@gmail.com}}
\author{Weng Kin Ho}
\address{National Institute of Education, Nanyang Technological University, 1 Nanyang Walk, Singapore 637616}
\email{\href{mailto:wengkin.ho@nie.edu.sg}{wengkin.ho@nie.edu.sg}}
\date{}

\begin{document}

\begin{abstract}
The open subsets of a topological space $X$ are the points of a second space $\Op(X)$, the lattice of open sets with the Scott topology.
If $X$ is locally compact, then so is $\Op(X)$. We prove the converse for all Hausdorff spaces and for all regular spaces. This answers a
question of Jordan and Mynard. We also give an example of a space $X$ that is not even core-compact, although $\Op(X)$ is locally compact. This answers a question of Goubault-Larrecq.
Finally, we show that for every space $X$ the space of all lower semicontinuous functions from $X$ to $[0,\infty]$, with the Scott topology, is locally compact if and only if $\Op(X)$ is.
\end{abstract}

\maketitle

\section{Introduction}

The open subsets of a topological space $X$ are the points of a second space $\Op(X)$. Its topology is the \emph{Scott topology}, defined below. An open subset
of $X$ is the same as a continuous function from $X$ to the two-point Sierpi\'nski space. In this sense $\Op(X)$ is the simplest function space on $X$. Local
compactness plays a key role in the theory of function spaces, see~\cite{EH}. Taking complements turns $\Op(X)$ into a hyperspace: the set of all closed subsets of
$X$ with the upper Kuratowski topology, see~\cite{DGL}.

When is $\Op(X)$ locally compact? If $X$ is Hausdorff or regular, the answer is simple.

\begin{theorem}\label{thm:main}
Let $X$ be a Hausdorff space or a regular space. Then $\Op(X)$ is locally compact if and only if $X$ is locally compact.
\end{theorem}

Here a space is \emph{locally compact} if every neighbourhood of a point includes a compact neighbourhood of that point. It is \emph{regular} if
every neighbourhood of a point includes a closed neighbourhood of that point. We do not assume that compact spaces or regular spaces are Hausdorff. Without
an assumption on $X$ the theorem is false, see Section~\ref{sec:question}.

For example, the real line $\R$ is locally compact, but the space $\Q$ of rational numbers is not. Hence $\Op(\R)$ is locally compact, but $\Op(\Q)$ is
not.

One half of the theorem is well known: if $X$ is locally compact, then so is $\Op(X)$. This is true for every space $X$, and we recall the short
proof in Section~\ref{sec:easy}.

The other half appears to be new. Previously it was known for some classes of spaces, such as first-countable Hausdorff spaces. In 2011, Jordan and
Mynard~\cite[Problem~2.9]{JM} asked, in slightly different terms, whether it holds for all completely regular spaces. It does, because completely regular
spaces are regular. Section~\ref{sec:question} compares the theorem with earlier results, and Section~\ref{sec:example} gives an example that they do not cover.

\subsection*{Arbitrary spaces}
For arbitrary spaces we have to replace local compactness of $X$ by a weaker property. A space $X$ is \emph{core-compact} if every point $x$ of an open set $U$ has an open neighbourhood $G\subseteq U$ such
that every open cover of $U$ contains finitely many sets that cover $G$. For Hausdorff spaces and for regular spaces this is the same as local compactness, see Lemma~\ref{lem:cc}. If $X$ is core-compact, then
$\Op(X)$ is locally compact, see Section~\ref{sec:question}. In 2024, Goubault-Larrecq raised the question whether the converse is true for all spaces, in the electronic supplements to the book~\cite{GL}. The answer is no.

\begin{theorem}\label{thm:counter}
There is a space $X$ that is not core-compact, although $\Op(X)$ is locally compact. Moreover, $X$ is a sober $T_1$ space, and all compact subsets of $X$ are closed.
\end{theorem}

The points of this space are the positive integers and the real numbers in the interval $(0,1]$, where the integer $1$ and the real number $1$ count as two points. Its topology records for which exponents $r$ the sum of $1/n^r$ over a set of integers $n$ is finite. All
Hausdorff spaces have the three properties in the last sentence of the theorem. So these properties are not enough for Theorem~\ref{thm:main}. Section~\ref{sec:counter} contains the proof of Theorem~\ref{thm:counter} and the
definition of sober spaces. Section~\ref{sec:countable} gives a countable example, which is only a $T_0$ space.

\subsection*{Lower semicontinuous functions}
Another function space on $X$ is the set $\mathcal L(X)$ of all lower semicontinuous functions from $X$ to $[0,\infty]$, with the pointwise order and its Scott topology. Goubault-Larrecq also asked when this space is
locally compact, again in the supplements to~\cite{GL}, and proved there that $\Op(X)$ is locally compact if $\mathcal L(X)$ is. In Section~\ref{sec:lsc} we recall the definitions and show that the converse is also true, for every space $X$. So both theorems remain true if we
replace $\Op(X)$ by $\mathcal L(X)$. Moreover, if $\Op(X)$ is locally compact, then addition is a
continuous map from the product space $\mathcal L(X)\times\mathcal L(X)$ to $\mathcal L(X)$, see Corollary~\ref{cor:add}. This was known for core-compact spaces, see~\cite[Example~2.1]{GLJ}. The condition on $\Op(X)$ is not necessary. Using a theorem from~\cite{BGJL}, we show in Remark~\ref{rem:irrational} that addition is also continuous for the space $X$ of all irrational numbers, although $\Op(X)$ is not locally compact.

\subsection*{The Scott topology}
To keep the two spaces apart, we call a subset of the space $\Op(X)$ a \emph{family} and denote it by a script letter. Other sets of sets, such as open covers, are
called collections. A set \emph{contains} its elements and \emph{includes} its subsets.

A nonempty collection of sets is \emph{directed} if for any two of its members there is a member that includes both of them. For example, an
increasing sequence of sets is directed.

We shall use the following description of compactness, which holds in every space.
\begin{equation}\label{eq:compact}
\fact{A set is compact if and only if every directed collection of open sets that covers it has a member that includes it.}
\end{equation}
To see this, let a compact set be covered by a directed collection of open sets. Finitely many members cover the set, and there is a member that includes
all of these. This member includes the set. Conversely, suppose that a set has the property in~\eqref{eq:compact}, and take any open cover of it. The finite unions
of members of the cover form a directed collection, and so one of these finite unions includes the set.

A family $\mathcal S$ is \emph{Scott-open} if it has the following two properties.
\begin{enumerate}[label=\textup{(S\arabic*)},leftmargin=3.2em]
\item If $V\in\mathcal S$ and $W$ is an open set that includes $V$, then $W\in\mathcal S$.
\item If $\mathcal S$ contains the union of a directed collection of open sets, then $\mathcal S$ contains a member of this collection.
\end{enumerate}
Property~(S1) says that we never leave $\mathcal S$ when we make an open set larger. Property~(S2) says that if open sets grow and their union is in
$\mathcal S$, then one of them is already in $\mathcal S$.

The main example comes from a compact set $K\subseteq X$: \emph{the open sets that include $K$ form a Scott-open family.} Here (S1) is clear, and (S2)
is~\eqref{eq:compact}. Compactness is needed. For example, the open subsets of $\R$ that include the interval $(0,1)$ do not form a Scott-open family: the
intervals $(\frac1n,1-\frac1n)$ increase to $(0,1)$, but none of them includes $(0,1)$.

One-point sets are compact. So for every point $x\in X$ we have the Scott-open family
\[
\mathcal U_x=\{W\in\Op(X):x\in W\}.
\]

The Scott-open families are the open sets of a topology on $\Op(X)$, the Scott topology. The empty family and $\Op(X)$ are Scott-open, and so is every union
of Scott-open families. For the intersection of two Scott-open families $\mathcal S$ and $\mathcal S'$ only (S2) needs an argument. If a directed collection has
its union in $\mathcal S\cap\mathcal S'$, then it has a member in $\mathcal S$ and a member in $\mathcal S'$. A member that includes both of them belongs to
$\mathcal S\cap\mathcal S'$ by~(S1).

The following table shows how we use words and letters in the two spaces.
\begin{center}
\renewcommand{\arraystretch}{1.25}
\begin{tabular}{@{\hspace{0.6em}}l@{\hspace{2.6em}}l@{\hspace{2.6em}}l@{\hspace{0.6em}}}
 & \emph{in $X$} & \emph{in $\Op(X)$}\\
\hline
points & $x,y,z$ & open sets $U,V,W$\\
open subsets & $U,V,W$ & Scott-open families $\mathcal S$\\
compact subsets & $K$ & compact families $\mathcal K$
\end{tabular}
\end{center}

\subsection*{The idea of the proof of Theorem \textup{\ref{thm:main}}}
Suppose that $\Op(X)$ is locally compact, and let $x$ be a point of an open set $U$. We want to find a compact neighbourhood of $x$ inside $U$.

The family $\mathcal U_x$ is a neighbourhood of $U$ in $\Op(X)$, and so $U$ has a compact neighbourhood $\mathcal K$ in $\Op(X)$ with
$\mathcal K\subseteq\mathcal U_x$. All members of $\mathcal K$ are open neighbourhoods of $x$. Suppose for a moment that their intersection $P$ is a neighbourhood
of $x$ too. If open sets grow and their union is $U$, then one of them belongs to $\mathcal K$ and therefore includes $P$. So $P$ behaves almost like a compact set,
and we would nearly be done. But the intersection of infinitely many neighbourhoods can be very small.

The compactness of $\mathcal K$ should help here, because it lets us pass from infinitely many sets to finitely many. For this we would like
$\mathcal K$ to contain the intersection of any two of its members. Unfortunately this can fail.

The main trick is to replace every intersection $V\cap V'$ by the larger set $(V\cap V')\cup A$, with the same open set $A$ for all of them. We choose $A$ away
from $x$, so that nothing changes near $x$. But the sets become much larger.
If $X$ is Hausdorff or regular, then even a small neighbourhood of $x$ turns into almost all of $X$ when we add all points that are not close to $x$, and
by~(S1) and~(S2) such large sets belong to $\mathcal K$. So we find an $A$ with $(V\cap V')\cup A\in\mathcal K$ for all $V,V'\in\mathcal K$, and this is enough.

The proof is self-contained. Section~\ref{sec:tools} provides two tools, and Section~\ref{sec:proof} contains the proof itself.

\section{From \texorpdfstring{$X$}{X} to \texorpdfstring{$\Op(X)$}{O(X)}}\label{sec:easy}

This half of Theorem~\ref{thm:main} is well known, see~\cite[Lemma~5.2]{EH}. Its proof is a good first exercise with Scott-open families. We write $\inn(K)$ for the
interior of~$K$.

\begin{proposition}\label{prop:easy}
If a space $X$ is locally compact, then so is $\Op(X)$.
\end{proposition}

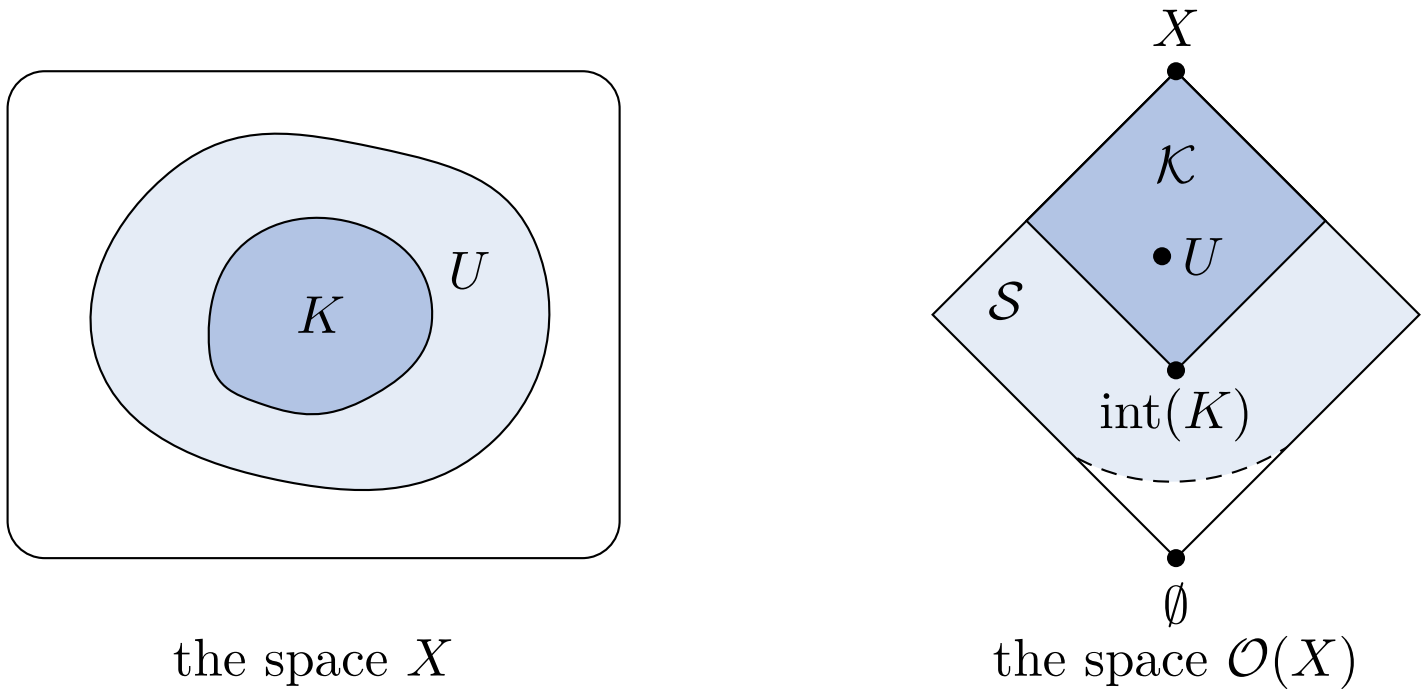
\begin{figure}[!ht]
\centering
\begin{tikzpicture}[scale=0.92,pt/.style={circle,fill=black,inner sep=1.2pt},every node/.style={font=\small}]
% the space X
\draw[rounded corners=7pt] (-2.2,-1.75) rectangle (2.2,1.75);
\draw[fill=NavyBlue!9] plot[smooth cycle,tension=0.8] coordinates {(-1.55,-0.35) (-1.0,1.05) (0.45,1.2) (1.6,0.5) (1.3,-0.9) (-0.2,-1.2)};
\draw[fill=NavyBlue!30] plot[smooth cycle,tension=0.8] coordinates {(-0.75,-0.25) (-0.45,0.55) (0.45,0.6) (0.85,-0.05) (0.35,-0.62) (-0.35,-0.65)};
\node at (0.05,0) {$K$};
\node at (1.12,0.32) {$U$};
\node at (0,-2.5) {the space $X$};
% the space O(X)
\begin{scope}[shift={(6.2,0)}]
\coordinate (B) at (0,-1.75);
\coordinate (T) at (0,1.75);
\coordinate (L) at (-1.75,0);
\coordinate (R) at (1.75,0);
\coordinate (q) at (0,-0.4);
\begin{scope}
\clip (B)--(R)--(T)--(L)--cycle;
\fill[NavyBlue!9] (-1.9,1.9)--(-1.9,-0.5) .. controls (-1.2,-0.4) and (-0.95,-1.22) .. (0,-1.2) .. controls (0.95,-1.18) and (1.2,-0.35) .. (1.9,-0.5)--(1.9,1.9)--cycle;
\draw[densely dashed] (-1.9,-0.5) .. controls (-1.2,-0.4) and (-0.95,-1.22) .. (0,-1.2) .. controls (0.95,-1.18) and (1.2,-0.35) .. (1.9,-0.5);
\end{scope}
\draw[fill=NavyBlue!30] (q)--(1.075,0.675)--(T)--(-1.075,0.675)--cycle;
\draw (B)--(R)--(T)--(L)--cycle;
\node[pt,label={[label distance=-1pt]above:$X$}] at (T) {};
\node[pt,label={[label distance=-1pt]below:$\emptyset$}] at (B) {};
\node[pt] at (q) {};
\node at (0,-0.72) {$\inn(K)$};
\node[pt,label={[label distance=-2pt]right:$U$}] at (-0.1,0.42) {};
\node at (0,1.08) {$\mathcal K$};
\node at (-1.22,0.1) {$\mathcal S$};
\node at (0,-2.5) {the space $\Op(X)$};
\end{scope}
\end{tikzpicture}
\caption{The proof of Proposition~\ref{prop:easy}. On the right, the points are open subsets of $X$, and larger sets are drawn higher up.}
\label{fig:easy}
\end{figure}

\begin{proof}
Let $\mathcal S$ be a Scott-open family and $U\in\mathcal S$. We look for a compact neighbourhood $\mathcal K$ of $U$ in $\Op(X)$ with
$\mathcal K\subseteq\mathcal S$.

Since $X$ is locally compact, $U$ is the union of the open sets $\inn(K)$, where $K$ runs through the compact subsets of $U$. These open sets form a directed
collection, because $\inn(K)\cup\inn(K')\subseteq\inn(K\cup K')$ and $K\cup K'$ is compact. By~(S2) there is a compact set $K\subseteq U$ with
$\inn(K)\in\mathcal S$. Let
\[
\mathcal K=\{W\in\Op(X):\inn(K)\subseteq W\},
\]
see Figure~\ref{fig:easy}. This family has the properties that we want:
\begin{itemize}
\item $\mathcal K\subseteq\mathcal S$ by~(S1), because $\inn(K)\in\mathcal S$.
\item $\mathcal K$ is a neighbourhood of $U$, because it includes the Scott-open family of all open sets that include $K$, and $U$ belongs to this family.
\item $\mathcal K$ is compact. Indeed, if Scott-open families cover $\mathcal K$, then one of them contains $\inn(K)$, and by~(S1) this family
includes~$\mathcal K$.\qedhere
\end{itemize}
\end{proof}

\section{Two tools for the converse}\label{sec:tools}

\subsection*{Compact families}
The first tool is Lemma~\ref{lem:pairs}: if $\mathcal K$ is a compact family, then the intersections $V\cap V'$ with $V,V'\in\mathcal K$ also form a compact family.
We first prepare its proof. In the space $\Op(X)$, \eqref{eq:compact} gives the following rule.
\begin{equation}\label{eq:rule}
\fact{If a directed collection of Scott-open families covers a compact family $\mathcal K$, then one of these families includes $\mathcal K$.}
\end{equation}
We also need two continuous maps. Let $A$ be a fixed open subset of $X$. Then the maps
\begin{equation}\label{eq:maps}
W\mapsto W\cap A\qquad\text{and}\qquad W\mapsto W\cup A
\end{equation}
from $\Op(X)$ to $\Op(X)$ are continuous. To see this, let $\varphi$ be one of them. If $W\subseteq W'$, then $\varphi(W)\subseteq\varphi(W')$. If $W$ is
the union of a directed collection of open sets $W_i$, then the sets $\varphi(W_i)$ form a directed collection with union $\varphi(W)$. Therefore, if $\mathcal
S$ is Scott-open, then the family of all $W\in\Op(X)$ with $\varphi(W)\in\mathcal S$ also has the properties~(S1) and~(S2).

The next lemma is needed only for the proof of Lemma~\ref{lem:pairs}.

\begin{lemma}\label{lem:all}
Let $\mathcal K$ be a compact family and $\mathcal S$ a Scott-open family. Then the family
\[
\mathcal W=\{W\in\Op(X):V\cap W\in\mathcal S\text{ for all }V\in\mathcal K\}
\]
is Scott-open.
\end{lemma}

\begin{proof}
Property~(S1) is clear. For~(S2), let $W\in\mathcal W$ be the union of a directed collection of open sets $W_j$. We have to find one $j$ with
$V\cap W_j\in\mathcal S$ for all $V\in\mathcal K$. For every $j$ we collect the sets $V$ for which this $j$ works:
\[
\mathcal V_j=\{V\in\Op(X):V\cap W_j\in\mathcal S\}.
\]
These families are Scott-open by the continuity of the maps~\eqref{eq:maps}, and they form a directed collection, because they grow with $W_j$. They cover
$\mathcal K$. Indeed, if $V\in\mathcal K$, then the sets $V\cap W_j$ form a directed collection with union $V\cap W\in\mathcal S$, and by~(S2) one of them belongs to
$\mathcal S$. Now \eqref{eq:rule} gives a $j$ with $\mathcal K\subseteq\mathcal V_j$. This is the $j$ that we need.
\end{proof}

\begin{lemma}\label{lem:pairs}
Let $\mathcal K$ be a compact family. Then the family of all intersections $V\cap V'$ with $V,V'\in\mathcal K$ is also compact.
\end{lemma}

\begin{proof}
Let a directed collection of Scott-open families $\mathcal S_i$ cover the family of all these intersections. By~\eqref{eq:compact} we have to find one $i$ with
$V\cap V'\in\mathcal S_i$ for all $V,V'\in\mathcal K$.

First we fix $V'\in\mathcal K$. The families $\{V\in\Op(X):V\cap V'\in\mathcal S_i\}$ are Scott-open by the continuity of the maps~\eqref{eq:maps}. They form a directed
collection, because they grow with $\mathcal S_i$, and they cover $\mathcal K$. By~\eqref{eq:rule} there is an $i$ such that $V\cap V'\in\mathcal S_i$ for all
$V\in\mathcal K$.

This $i$ can depend on $V'$. To find one $i$ for all $V'$, let
\[
\mathcal W_i=\{W\in\Op(X):V\cap W\in\mathcal S_i\text{ for all }V\in\mathcal K\}.
\]
We have just seen that every $V'\in\mathcal K$ belongs to some $\mathcal W_i$. So these families cover $\mathcal K$. They are Scott-open by Lemma~\ref{lem:all}, and they
form a directed collection, because they grow with $\mathcal S_i$. By~\eqref{eq:rule} there is an $i$ with $\mathcal K\subseteq\mathcal W_i$. This is the $i$ that we
need.
\end{proof}

\subsection*{Core-compact spaces}
The second tool is about the space $X$. If $X$ is Hausdorff or regular, it lets us replace local compactness by the following property, which at first sight is weaker.

\begin{definition}\label{def:cc}
A space $X$ is \emph{core-compact} if for every open set $U$ and every point $x\in U$ there is an open set $G$ with $x\in G\subseteq U$ such that every
open cover of $U$ contains finitely many sets that cover $G$.
\end{definition}

Every locally compact space is core-compact: for $G$ we can take the interior of a compact neighbourhood of $x$ that is included in $U$. For Hausdorff
spaces and for regular spaces the converse is also true. We use the assumption on $X$ in the following form.
\begin{equation}\label{eq:separation}
\fact{If $U$ is an open set, $z\in U$ and $y\notin U$, then $z$ and $y$ have disjoint open neighbourhoods.}
\end{equation}
If $X$ is Hausdorff, this holds because $z\ne y$. If $X$ is regular, then $z$ has a closed neighbourhood $C$ with $C\subseteq U$, and $\inn(C)$ and
$X\setminus C$ are disjoint open neighbourhoods of $z$ and $y$.
For Hausdorff spaces the following lemma is well known, see~\cite[Section~5]{EH}.

\begin{lemma}\label{lem:cc}
Let $X$ be a Hausdorff space or a regular space. If $X$ is core-compact, then $X$ is locally compact.
\end{lemma}

\begin{proof}
Let $U$ be an open set and $x\in U$. We use core-compactness twice. First we choose an open set $G$ with $x\in G\subseteq U$ such that every open cover of $U$
contains finitely many sets that cover $G$. Then we choose an open set $G'$ with $x\in G'\subseteq G$ such that every open cover of $G$ contains finitely many
sets that cover $G'$. Let $K=\cl(G')$ be the closure of $G'$. We show that $K\subseteq G$ and that $K$ is compact. Then $K$ is a compact neighbourhood of $x$
with $K\subseteq U$.

\emph{$K$ is included in $G$.} Let $y\notin G$. By~\eqref{eq:separation} every point $z\in G$ has an open neighbourhood $O_z$ with $y\notin\cl(O_z)$. These
neighbourhoods cover $G$, so finitely many of them cover $G'$. The closures of these finitely many sets cover $K$, and hence $y\notin K$.

\emph{$K$ is compact.} Take an open cover of $K$. Together with the open set $X\setminus K$ it covers $X$, and in particular $U$. By the choice of $G$, finitely many
of these sets cover $G$, and hence $K$. The set $X\setminus K$ contains no point of $K$, and so we can leave it out.
\end{proof}

\section{From \texorpdfstring{$\Op(X)$}{O(X)} to \texorpdfstring{$X$}{X}}\label{sec:proof}

We now prove the new half of Theorem~\ref{thm:main}. Let $X$ be Hausdorff or regular, and let $\Op(X)$ be locally compact.
By Lemma~\ref{lem:cc} it is enough to show that $X$ is core-compact.

Let $U$ be an open set and $x\in U$. We have to find an open set $G$ with $x\in G\subseteq U$ such that every open cover of $U$ contains finitely many sets that
cover $G$.

The family $\mathcal U_x$ of all open sets that contain $x$ is Scott-open, and it contains $U$. As $\Op(X)$ is locally compact, $U$ has a compact neighbourhood
$\mathcal K$ in $\Op(X)$ with $\mathcal K\subseteq\mathcal U_x$. We fix $\mathcal K$ and write $\inn(\mathcal K)$ for its interior in $\Op(X)$. We use only three facts:
\begin{itemize}
\item $\mathcal K$ is compact;
\item $\inn(\mathcal K)$ is Scott-open and contains $U$;
\item every member of $\mathcal K$ contains $x$.
\end{itemize}

\step{1}{small sets become large}
We first describe the open sets that can serve as the set $A$ in the idea of the proof. From now on, $N$ always denotes an open set that contains $x$. For every
such $N$ let
\[
A_N=X\setminus\cl(N).
\]
On the real line, $N=(x-\varepsilon,x+\varepsilon)$ gives the set $A_N$ of all points whose distance from $x$ is greater than $\varepsilon$. In general, $A_N$ is
open, and it grows when $N$ shrinks.

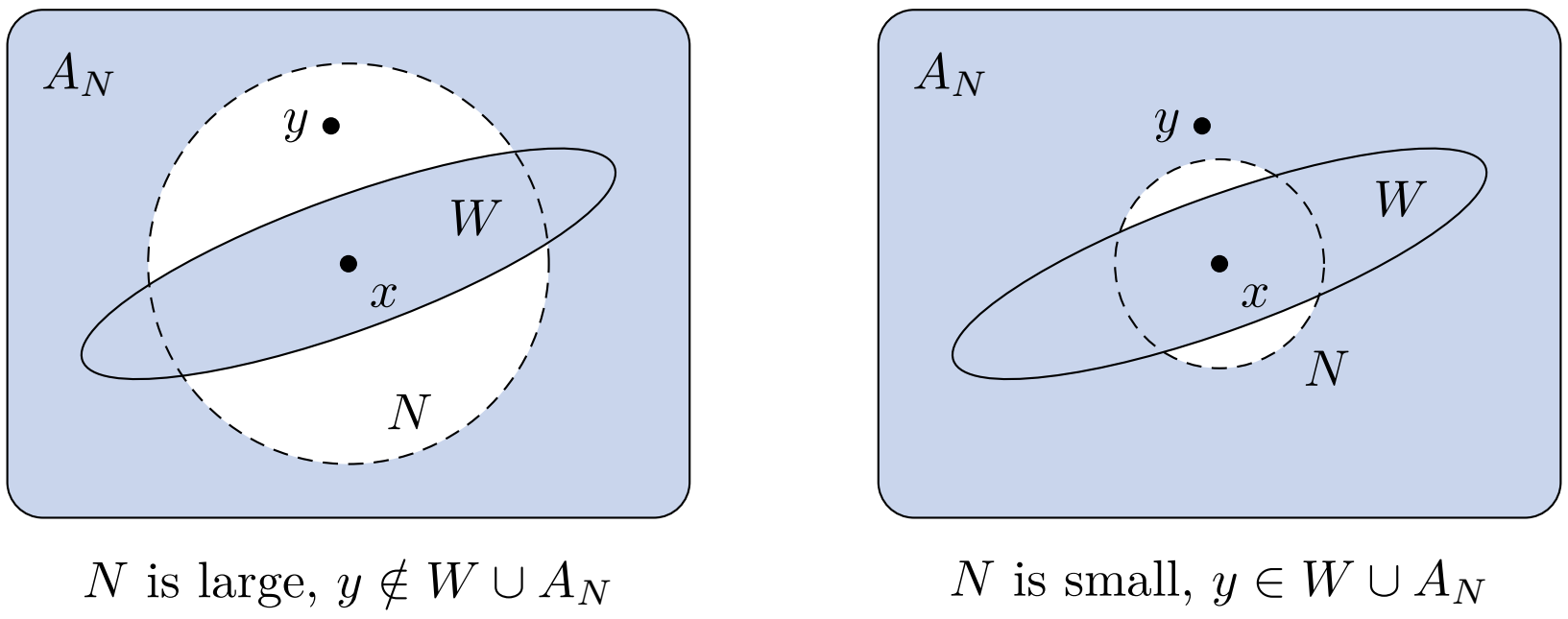
\begin{figure}[ht]
\centering
\begin{tikzpicture}[cov/.style={fill=NavyBlue!20},pt/.style={circle,fill=black,inner sep=1.2pt},every node/.style={font=\small}]
\newcommand{\frm}{(-2.35,-1.75) rectangle (2.35,1.75)}
% N large
\begin{scope}
  \clip[rounded corners=7pt] \frm;
  \fill[cov] \frm;
  \fill[white] (0,0) circle (1.38);
  \fill[cov,rotate=20] (0,0) ellipse (1.95 and 0.46);
  \draw[rotate=20] (0,0) ellipse (1.95 and 0.46);
  \draw[densely dashed] (0,0) circle (1.38);
\end{scope}
\draw[rounded corners=7pt] \frm;
\node[pt,label={[label distance=-1.5pt]below right:$x$}] at (0,0) {};
\node[pt,label={[label distance=-1.5pt]left:$y$}] at (-0.12,0.95) {};
\node at (0.88,0.32) {$W$};
\node at (0.42,-1.02) {$N$};
\node at (-1.85,1.3) {$A_N$};
\node at (0,-2.2) {$N$ is large, $y\notin W\cup A_N$};
% N small
\begin{scope}[shift={(6,0)}]
  \begin{scope}
    \clip[rounded corners=7pt] \frm;
    \fill[cov] \frm;
    \fill[white] (0,0) circle (0.72);
    \fill[cov,rotate=20] (0,0) ellipse (1.95 and 0.46);
    \draw[rotate=20] (0,0) ellipse (1.95 and 0.46);
    \draw[densely dashed] (0,0) circle (0.72);
  \end{scope}
  \draw[rounded corners=7pt] \frm;
  \node[pt,label={[label distance=-1.5pt]below right:$x$}] at (0,0) {};
  \node[pt,label={[label distance=-1.5pt]left:$y$}] at (-0.12,0.95) {};
  \node at (1.25,0.45) {$W$};
  \node at (0.74,-0.72) {$N$};
  \node at (-1.85,1.3) {$A_N$};
  \node at (0,-2.2) {$N$ is small, $y\in W\cup A_N$};
\end{scope}
\end{tikzpicture}
\caption{Step~1. The dashed circle bounds $N$, and $A_N$ is everything outside it. The shaded set is $W\cup A_N$. When $N$ shrinks, the shaded set grows, and
every point $y$ is reached at some stage.}
\label{fig:step}
\end{figure}

Let $W\in\mathcal U_x$, that is, let $W$ be any open set that contains $x$. We claim that
\begin{equation}\label{eq:grow}
\fact{the sets $W\cup A_N$ form a directed collection with union $X$,}
\end{equation}
see Figure~\ref{fig:step}. The collection is directed, because $A_{N\cap N'}$ includes $A_N$ and $A_{N'}$. For the union, let $y\notin W$.
By~\eqref{eq:separation} the points $x$ and $y$ have disjoint open neighbourhoods $N$ and $M$. Then $y\notin\cl(N)$, that is, $y\in A_N$.

As $\inn(\mathcal K)$ contains $U$, it contains $X$ by~(S1). From~\eqref{eq:grow} and~(S2) we get:
\begin{equation}\label{eq:large}
\fact{For every $W\in\mathcal U_x$ there is an $N$ with $W\cup A_N\in\inn(\mathcal K)$.}
\end{equation}

\step{2}{a family that is closed under intersections}
The $N$ in~\eqref{eq:large} depends on $W$. We now find one $N$ that works for all sets $W=V\cap V'$ with $V,V'\in\mathcal K$. For every $N$ let
\[
\mathcal F_N=\{V\in\Op(X):V\cup A_N\in\inn(\mathcal K)\}.
\]
These families are Scott-open by the continuity of the maps~\eqref{eq:maps}, and they form a directed collection, because $\mathcal F_N$ grows when $N$
shrinks. By~\eqref{eq:large} they cover $\mathcal U_x$.

All intersections $V\cap V'$ with $V,V'\in\mathcal K$ belong to $\mathcal U_x$, and by Lemma~\ref{lem:pairs} they form a compact family. By~\eqref{eq:rule} there is
one $N$ such that $\mathcal F_N$ contains all of them. We fix this $N$ and write $A=A_N$ and $\mathcal F=\mathcal F_N$. Then
\begin{equation}\label{eq:A}
(V\cap V')\cup A\in\inn(\mathcal K)\quad\text{for all }V,V'\in\mathcal K.
\end{equation}
In Step~3 we need intersections of more than two sets. Therefore we show that
\begin{equation}\label{eq:F}
V\cap V'\in\mathcal F\quad\text{for all }V,V'\in\mathcal F.
\end{equation}
Let $V,V'\in\mathcal F$. Then $V\cup A$ and $V'\cup A$ belong to $\mathcal K$. We apply~\eqref{eq:A} to these two sets and see that $\inn(\mathcal K)$
contains
\[
\bigl((V\cup A)\cap(V'\cup A)\bigr)\cup A=(V\cap V')\cup A .
\]
This means that $V\cap V'\in\mathcal F$.

\step{3}{the open set $G$}
From Steps~1 and~2 we need only the following facts.
\begin{itemize}
\item $\mathcal F$ is Scott-open. It contains $U$, because $U\cup A\in\inn(\mathcal K)$ by~(S1).
\item The intersection of finitely many members of $\mathcal F$ belongs to $\mathcal F$, by~\eqref{eq:F}.
\item If $V\in\mathcal F$, then $V\cup A\in\mathcal K$.
\item $N$ is an open set that contains $x$, and $A$ contains no point of $N$.
\end{itemize}
Let $P$ be the intersection of all members of $\mathcal F$, and let $G$ be the interior of $P$. Then $G\subseteq P\subseteq U$. We show that $G$ has the other two
properties that we need.

\emph{The point $x$ belongs to $G$.} It is enough to find a member $W$ of $\mathcal K$ that contains no point of $N\setminus P$. Indeed, for such a $W$ the
set $W\cap N$ is open, contains $x$ and is included in $P$, and so $x\in G$.

Suppose that there is no such $W$. Then every member of $\mathcal K$ contains a point of $N\setminus P$. In other words, the Scott-open families $\mathcal U_r$
with $r\in N\setminus P$ cover $\mathcal K$. As $\mathcal K$ is compact, there are finitely many points $r_1,\dots,r_n\in N\setminus P$ such that
\begin{equation}\label{eq:points}
\fact{every member of $\mathcal K$ contains at least one of the points $r_1,\dots,r_n$.}
\end{equation}

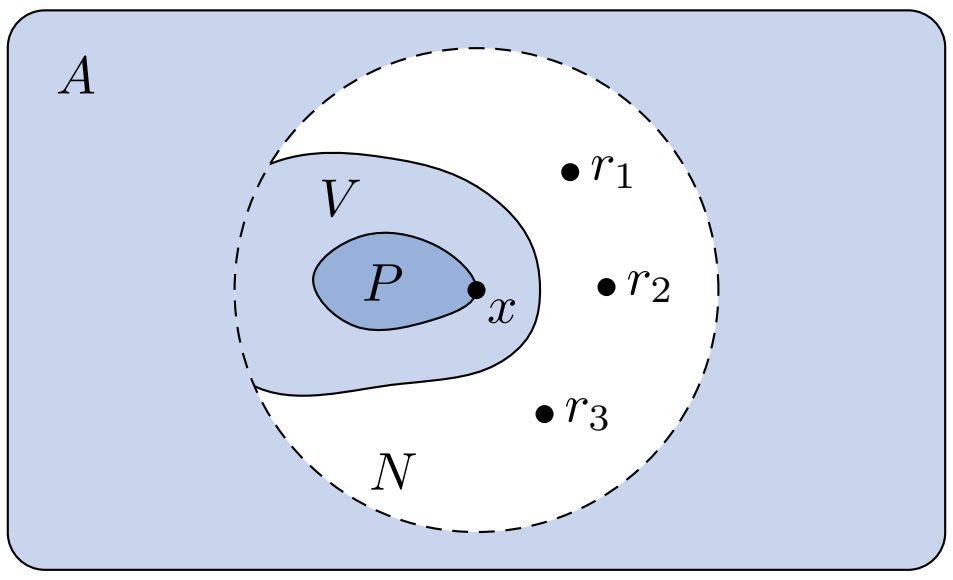
\begin{figure}[ht]
\centering
\begin{tikzpicture}[cov/.style={fill=NavyBlue!20},pt/.style={circle,fill=black,inner sep=1.2pt},every node/.style={font=\small}]
\newcommand{\frm}{(-3.1,-1.85) rectangle (3.1,1.85)}
\begin{scope}
  \clip[rounded corners=7pt] \frm;
  \fill[cov] \frm;
  \fill[white] (0,0) circle (1.6);
  \begin{scope}
    \clip (0,0) circle (1.6);
    \draw[fill=NavyBlue!20] plot[smooth cycle,tension=0.7] coordinates {(0.42,0.02) (0.18,0.55) (-0.5,0.86) (-1.4,0.82) (-2.0,0.2) (-1.5,-0.62) (-0.5,-0.62) (0.2,-0.45)};
  \end{scope}
  \draw[fill=NavyBlue!42] plot[smooth cycle,tension=0.7] coordinates {(0,0) (-0.28,0.3) (-0.75,0.36) (-1.08,0.08) (-0.8,-0.24) (-0.3,-0.2)};
  \draw[densely dashed] (0,0) circle (1.6);
\end{scope}
\draw[rounded corners=7pt] \frm;
\node[pt] at (0,0) {};
\node at (0.17,-0.14) {$x$};
\node at (-0.62,0.05) {$P$};
\node at (-0.9,0.61) {$V$};
\node[pt,label={[label distance=-2pt]right:$r_1$}] at (0.62,0.78) {};
\node[pt,label={[label distance=-2pt]right:$r_2$}] at (0.86,0.02) {};
\node[pt,label={[label distance=-2pt]right:$r_3$}] at (0.45,-0.82) {};
\node at (-0.55,-1.2) {$N$};
\node at (-2.65,1.42) {$A$};
\end{tikzpicture}
\caption{Step~3. The picture shows the case that we exclude, with $x$ on the boundary of $P$. The shaded set $V\cup A$ would be a member of $\mathcal K$ that contains
none of the points $r_1,\dots,r_n$.}
\label{fig:points}
\end{figure}

But we can construct a member of $\mathcal K$ that contains none of these points, see Figure~\ref{fig:points}. For every $i$ we have $r_i\notin P$, so there is
a set $V_i\in\mathcal F$ with $r_i\notin V_i$. The set
\[
V=V_1\cap\dots\cap V_n
\]
belongs to $\mathcal F$, and so $V\cup A\in\mathcal K$. The set $V$ contains no $r_i$, because $r_i\notin V_i$. The set $A$ contains no $r_i$, because $r_i\in N$. Thus
$V\cup A$ is a member of $\mathcal K$ that contains none of the points $r_1,\dots,r_n$. This contradicts~\eqref{eq:points}.

\emph{Every open cover of $U$ contains finitely many sets that cover $G$.} Take an open cover of $U$. The finite unions of its members form a directed collection,
and the union of this collection includes $U$. Therefore this union belongs to $\mathcal F$ by~(S1), and one of the finite unions belongs to $\mathcal F$ by~(S2). This
finite union includes $P$, and hence $G$.

We have shown that $X$ is core-compact. This completes the proof of Theorem~\ref{thm:main}.\hfill\qedsymbol

\subsection*{Remarks}
The assumption that $X$ is Hausdorff or regular was used only in the form~\eqref{eq:separation}. Spaces with this property are called preregular or~$R_1$, and
Theorem~\ref{thm:main} holds for all of them.

Two parts of the proof have forerunners in~\cite{JM}, where Scott-open families are called compact families. If $\Op(X)$ is core-compact, then
Lemma~\ref{lem:pairs} also follows from the proof
of~\cite[Theorem~3.2]{JM}, which shows that the map $(V,V')\mapsto V\cap V'$ is continuous. Step~3 uses an idea from the proof of~\cite[Theorem~3.3]{JM}. There the
role of $\mathcal F$ is played by the family of all open sets that include a given compact set. This family is closed under intersections from the start, and no set
$A$ is needed.

\section{The question of Jordan and Mynard}\label{sec:question}

Jordan and Mynard~\cite[Problem~2.9]{JM} asked:
\begin{quote}
``Are there completely regular non locally compact topological spaces $X$ such that $T[X,\$]$ is core compact?''
\end{quote}
Here $\$$ is the Sierpi\'nski space, and $T[X,\$]$ is the space $\Op(X)$. The question is therefore about core-compactness of $\Op(X)$, which at first sight is weaker
than local compactness. But for the space $\Op(X)$ the two properties are equivalent, see~\cite[Lemmas~4.17 and~4.18]{CK}. This follows from a theorem of Xi and Lawson~\cite{XL} and a theorem that
was proved independently by Lawson, Wu and Xi~\cite{LWX} and by Xu, Shen, Xi and Zhao~\cite{XSXZ}. Hence Theorem~\ref{thm:main} has the following consequence.

\begin{corollary}\label{cor:cc}
Let $X$ be a Hausdorff space or a regular space. If $\Op(X)$ is core-compact, then $X$ is locally compact.
\end{corollary}

Since completely regular spaces are regular, the answer to the question is no.

\subsection*{Earlier results}
Theorem~\ref{thm:main} is false for arbitrary spaces. If $X$ is core-compact, then $\Op(X)$ is locally compact, see~\cite[Lemma~5.2]{EH}, but $X$ need not be
locally compact, by an example of Hofmann and Lawson~\cite[Section~7]{HL}, see also~\cite[Exercise~V-5.25]{GHK}. For arbitrary spaces the natural question is therefore: if $\Op(X)$ is core-compact, must $X$ be
core-compact? The answer is yes for the following spaces.
\begin{enumerate}[label=\textup{(\Alph*)}]
\item Quotients of core-compact spaces. This follows from~\cite[Theorem~2.7]{JM}, see also~\cite[p.~150]{JM}. The class contains all Hausdorff $k$-spaces and all sequential spaces,
see~\cite[Corollary~3.4]{ELS}, and in particular all first-countable spaces and all second-countable spaces. For first-countable Hausdorff spaces, Jordan and Mynard credit the
result to Lin and Song~\cite{LS}, see~\cite[Remark~2.8]{JM}. By Lemma~\ref{lem:poset}, the class also contains all partially ordered sets with the Scott topology.
\item Consonant spaces, see~\cite[Corollary~3.4]{JM}. The definition is given in Section~\ref{sec:example}.
\end{enumerate}
For arbitrary spaces this is the question of Goubault-Larrecq from the introduction. The answer is no, by Theorem~\ref{thm:counter}, because every locally compact space is core-compact.
The supplements to~\cite{GL} also treat two special cases in a different way: second-countable spaces, where the result is due to de~Brecht, and partially ordered sets with the Scott topology,
where it is due to Jia, see also~\cite[Remark~3.B]{GLr}.

For the lattice of closed sets the analogous question was asked by Chen and Kou~\cite[Problem~4.9]{CK} and answered positively by Chen~\cite[Corollary~B.9]{Ch}.

The Scott topology of a partially ordered set is defined as for $\Op(X)$, with the order instead of inclusion and suprema instead of unions. In~(S2) we then
consider all directed subsets that have a supremum. The following lemma shows that these spaces belong to class~(A). If every directed subset has a supremum, then it follows from a theorem of Escard\'o, Lawson and Simpson~\cite[Theorem~4.7]{ELS}. The general
case has a short direct proof.

\begin{lemma}\label{lem:poset}
Every partially ordered set with the Scott topology is a quotient of a locally compact space.
\end{lemma}

\begin{proof}
Let $P$ be a partially ordered set. For every directed set $D\subseteq P$ that has a supremum, let $Z_D$ be the set that consists of the elements of $D$ and one new point $\infty_D$. We
call a nonempty subset of $Z_D$ open if it contains $\infty_D$, at least one element of $D$, and with every element of $D$ all larger elements of $D$. Together with the empty set, these sets
form a topology. For the intersection of two of them, note that two elements of $D$ always have a common upper bound in $D$.

For $d\in D$ let $N_d$ be the set that consists of $\infty_D$ and all $d'\in D$ with $d'\ge d$. This is the smallest open set that contains $d$, and so it is compact. Every open set that
contains $\infty_D$ also contains an element $d$ of $D$, and so it includes $N_d$, which is a neighbourhood of $\infty_D$. Hence $Z_D$ is locally compact, and so is the disjoint union $Z$ of all
these spaces $Z_D$.

Let $f\colon Z\to P$ be the map that sends every element of $D$ to itself and $\infty_D$ to the supremum of $D$, for all $D$. This map is surjective, because one-point sets are directed. It remains
to show that a set $U\subseteq P$ is Scott-open if and only if $f^{-1}(U)$ is open. By the definition of the open subsets of $Z_D$, the set $f^{-1}(U)$ is open if and only if every directed set $D$ with a supremum
has the following two properties.
\begin{itemize}
\item If $U$ contains an element of $D$, then $U$ contains all larger elements of $D$ and the supremum of $D$.
\item If $U$ contains the supremum of $D$, then $U$ contains an element of $D$.
\end{itemize}
The second property for all $D$ is~(S2). The first property for all $D$ is~(S1): it follows from~(S1), and for $x\le y$ and $D=\{x,y\}$ it says that $y\in U$ if $x\in U$.
\end{proof}

\section{An example}\label{sec:example}

We describe a countable, completely regular space $H$ that is not locally compact. By Theorem~\ref{thm:main} the space $\Op(H)$ is not locally compact either. The
earlier results do not show this: $H$ belongs to neither of the classes (A) and~(B), and infraconsonance, another tool from~\cite{JM}, does not help either. The proof of
Theorem~\ref{thm:main} does not use this section.

\subsection*{The space $H$}
We give every positive integer $n$ the weight $1/n$. For a set $D$ of positive integers let
\[
s(D)=\sum_{n\in D}\frac1n
\]
be the total weight of $D$. We call $D$ \emph{small} if this sum is finite. For example, the powers of $2$ form a small set, but the set $\N$ of all positive integers
is not small. Finite sets are small, and subsets of small sets are small. The union of two small sets is small, because $s(D\cup D')\le s(D)+s(D')$.

The points of $H$ are the positive integers and one more point $\infty$. All subsets of $\N$ are open in $H$. A set that contains $\infty$ is open in $H$ if
it misses only a small set of integers. This is a topology by the properties of small sets that we have just listed. The set $\{\infty\}$ is not open, because
$\N$ is not small.

If two points of $H$ are different, then one of them is an integer $n$, and $\{n\}$ and $H\setminus\{n\}$ are disjoint open sets. Hence $H$ is a Hausdorff space.
Every open set that contains $\infty$ is also closed, because its complement is a subset of~$\N$. Thus every point of $H$ has a base of neighbourhoods that are both
open and closed, and so $H$ is completely regular.

We shall use the following property of $H$ twice.
\begin{equation}\label{eq:H}
\fact{If $D\subseteq H$ is infinite, then $H$ is the union of open sets $E_1\subseteq E_2\subseteq\cdots$ such that no $E_j$ includes $D$.}
\end{equation}
Indeed, choose different integers $n_1,n_2,\dots$ in $D$ with $n_k\ge2^k$. The total weight of $\{n_1,n_2,\dots\}$ is at most
$\frac12+\frac14+\frac18+\cdots=1$, so this set is small. Hence the sets ${E_j=H\setminus\{n_j,n_{j+1},\dots\}}$ are open. They increase with $j$, their union is
$H$, and $E_j$ does not contain the element $n_j$ of $D$.

\subsection*{$H$ is not locally compact}
By~\eqref{eq:H} and~\eqref{eq:compact} every compact subset of $H$ is finite. But a neighbourhood of $\infty$ is never finite, because it misses only a small set of
integers and $\N$ is not small. Therefore $\infty$ has no compact neighbourhood.

\subsection*{$H$ belongs to neither of the classes \textup{(A)} and \textup{(B)}}
\emph{\textup{(A)} $H$ is not a quotient of a core-compact space.} Let $Z$ be a core-compact space and $f\colon Z\to H$ a continuous map. We show that the set
$f^{-1}(\{\infty\})$ is open in $Z$. As $\{\infty\}$ is not open in $H$, it follows that $f$ is not a quotient map.

Let $z\in Z$ with $f(z)=\infty$. As $Z$ is core-compact, $z$ has an open neighbourhood $G$ such that every open cover of $Z$ contains finitely many sets that
cover $G$. We claim that $f(G)$ is finite. Otherwise there are open sets $E_j$ as in~\eqref{eq:H} for $D=f(G)$. The open sets $f^{-1}(E_j)$ increase with $j$ and cover
$Z$, so one of them includes $G$. Then $E_j$ includes $f(G)$, which is a contradiction.

As $f(G)$ is finite, the set $W=H\setminus(f(G)\cap\N)$ is open, and it contains $\infty$. On the open neighbourhood $G\cap f^{-1}(W)$ of $z$, the map $f$ takes
only the value $\infty$. So $f^{-1}(\{\infty\})$ is a neighbourhood of $z$. As $z$ was arbitrary, this set is open.

In particular, $H$ is not first-countable, and its topology is not the Scott topology of a partial order.

\emph{\textup{(B)} $H$ is not consonant.} Following Dolecki, Greco and Lechicki~\cite{DGL}, we call a space $X$ \emph{consonant} if for every Scott-open family $\mathcal S$ and every $U\in\mathcal S$ there is a compact set
$K\subseteq U$ such that $\mathcal S$ contains all open sets that include $K$.

For $\varepsilon>0$ let $\mathcal H_\varepsilon$ be the family of all open sets $W$ with
\[
\infty\in W\quad\text{and}\quad s(\N\setminus W)<\varepsilon .
\]
This family is Scott-open. Property~(S1) is clear. For~(S2), let $W\in\mathcal H_\varepsilon$ be the union of a directed collection of open sets. Some member $V$ of
the collection contains $\infty$. The set $D=W\setminus V$ is small, because it is a subset of $\N\setminus V$. Hence there is a finite set $F\subseteq D$ with
\[
s(\N\setminus W)+s(D\setminus F)<\varepsilon .
\]
As $F$ is finite, the collection has a member $V'$ that includes $V$ and $F$. Every integer outside $V'$ belongs to $\N\setminus W$ or to $D\setminus F$. Therefore
$s(\N\setminus V')<\varepsilon$, and $V'\in\mathcal H_\varepsilon$.

Now suppose that $H$ is consonant. As $\mathcal H_1$ contains $H$, there is a compact set $K\subseteq H$ such that $\mathcal H_1$ contains all open sets that
include $K$. The set $K$ is finite, so that $\N\setminus K$ is not small. Hence there is a finite set $F\subseteq\N\setminus K$ with $s(F)\ge1$. The open set
$H\setminus F$ includes $K$, but it does not belong to $\mathcal H_1$. This is a contradiction.

\subsection*{$H$ is infraconsonant}
Following Dolecki and Mynard~\cite{DM}, we call a space $X$ \emph{infraconsonant} if for every nonempty Scott-open family $\mathcal S$ there is a nonempty Scott-open family $\mathcal C$ such that
$C\cap C'\in\mathcal S$ for all $C,C'\in\mathcal C$. Jordan and Mynard~\cite[Theorem~3.2]{JM} proved that $X$ is infraconsonant if $\Op(X)$ is core-compact. For
some spaces this shows that $\Op(X)$ is not core-compact. It does not help for $H$, because $H$ is infraconsonant, as we now prove.

Let $\mathcal S$ be a nonempty Scott-open family of open subsets of $H$. Then $H\in\mathcal S$ by~(S1). We claim that $\mathcal H_\varepsilon\subseteq\mathcal S$ for some
$\varepsilon>0$.

Suppose that this is false. Then for every $n\ge1$ there is a set $W_n\in\mathcal H_{2^{-n}}$ that does not belong to $\mathcal S$. Let $D$ be the union of the sets
$\N\setminus W_n$. Then $s(D)\le\frac12+\frac14+\frac18+\cdots=1$, so $D$ is small, and the sets
\[
E_m=H\setminus\{d\in D:d>m\}
\]
are open. They increase with $m$, and their union is $H$. By~(S2) there is an $m$ with $E_m\in\mathcal S$. Choose $n$ with $2^n\ge m$. Every integer $d\notin W_n$
belongs to $D$ and satisfies $1/d\le s(\N\setminus W_n)<2^{-n}$. So $d>2^n\ge m$, and hence $d\notin E_m$. This shows that $E_m\subseteq W_n$, and $W_n\in\mathcal S$
by~(S1). This is a contradiction, and the claim is proved.

Let $\mathcal C=\mathcal H_{\varepsilon/2}$. We have seen that this family is Scott-open, and it contains $H$. If $C,C'\in\mathcal C$, then
\[
s\bigl(\N\setminus(C\cap C')\bigr)\le s(\N\setminus C)+s(\N\setminus C')<\varepsilon .
\]
Hence $C\cap C'\in\mathcal H_\varepsilon\subseteq\mathcal S$, and $H$ is infraconsonant. The first completely regular space that is infraconsonant but not consonant was
found by Jordan~\cite{J}.

\section{A counterexample for arbitrary spaces}\label{sec:counter}

We now prove Theorem~\ref{thm:counter}. Our space $X$ is similar to the space $H$ from Section~\ref{sec:example}. There the integer $n$ has the weight $1/n$, and there is one more
point~$\infty$. Now we use the weights $1/n^r$ for all $r>0$, and we add one point for every $r$ with $0<r\le1$.

\subsection*{Weights}
For a set $D$ of positive integers and a real number $r>0$ let
\[
s_r(D)=\sum_{n\in D}\frac1{n^r}\in[0,\infty].
\]
Thus $s_1(D)$ is the weight $s(D)$ from Section~\ref{sec:example}. If $D\subseteq D'$, then $s_r(D)\le s_r(D')$. Moreover,
\begin{equation}\label{eq:weights}
s_r\Bigl(\,\bigcup_iD_i\Bigr)\le\sum_is_r(D_i)\qquad\text{and}\qquad s_{r'}(D)\le s_r(D)\ \text{ if }r\le r'.
\end{equation}
The first statement holds because every integer in the union belongs to at least one of the sets $D_i$. The second holds because $n^r\le n^{r'}$ for every positive integer~$n$.
So if $s_r(D)$ is finite for one number $r$, then it is finite for all larger numbers. The \emph{exponent of convergence} of $D$ is
\[
e(D)=\inf\{r>0:s_r(D)<\infty\}.
\]
Hence $s_r(D)$ is finite for $r>e(D)$ and infinite for $0<r<e(D)$. The sum of $1/n^r$ over all positive integers $n$ is finite if and only if $r>1$. Therefore $e(\N)=1$, and $0\le e(D)\le1$ for
every $D$. Moreover,
\begin{equation}\label{eq:exponent}
e(D)\le e(D')\ \text{ if }D\subseteq D',\qquad\text{and}\qquad e(D\cup D')=\max\{e(D),e(D')\}.
\end{equation}
The first statement holds because $s_r(D)\le s_r(D')$. It also gives ``$\ge$'' in the second statement. For ``$\le$'', let $r$ be larger than $e(D)$ and $e(D')$. Then
$s_r(D\cup D')\le s_r(D)+s_r(D')<\infty$ by~\eqref{eq:weights}, and so $e(D\cup D')\le r$.

\emph{Examples.} Finite sets have exponent $0$. The set of all squares has exponent $\frac12$, because the sum of $1/k^{2r}$ over all $k$ is finite if and only if $r>\frac12$. If
$n_k\ge2^k$ for all $k$, then $\{n_1,n_2,\dots\}$ has exponent $0$, because the sum of $2^{-kr}$ is finite for every $r>0$.

\subsection*{The space $X$}
Let $I$ be the interval $(0,1]$ with its usual topology. The points of $X$ are the positive integers and the numbers in $I$, which we call \emph{levels}. The integer $1$ and the level $1$ are
different points. A set $W\subseteq X$ is open if it has the following two properties.
\begin{enumerate}[label=\textup{(\alph*)}]
\item $W\cap I$ is open in $I$.
\item Every level $r\in W$ satisfies $e(\N\setminus W)<r$.
\end{enumerate}
So an open set that contains the level $r$ can miss infinitely many integers, but the set of all missing integers must have an exponent less than $r$. Every set of integers is open, because it
contains no levels.

\emph{This is a topology.} The sets $\emptyset$ and $X$ are open. Let $V$ and $V'$ be open. Then $V\cap V'\cap I$ is open in $I$. The integers that $V\cap V'$ misses are those that $V$ misses and those
that $V'$ misses. So if $r$ is a level in $V\cap V'$, then $e(\N\setminus(V\cap V'))<r$ by~\eqref{eq:exponent}. Now let $W$ be the union of a collection of open sets. Then $W\cap I$ is open in $I$. If $r$ is a
level in $W$, then $r$ belongs to a member $V$ of the collection, and $e(\N\setminus W)\le e(\N\setminus V)<r$.

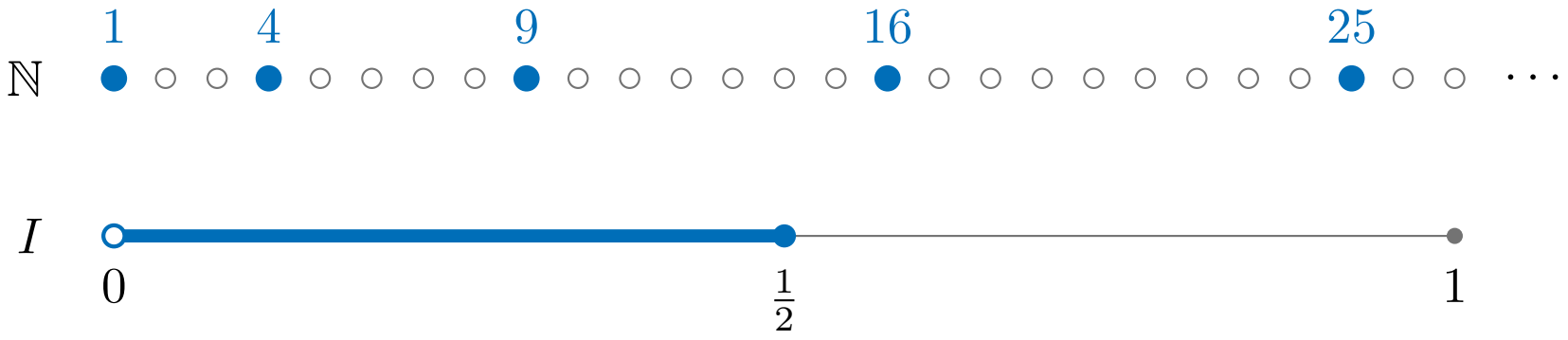
\begin{figure}[ht]
\centering
\begin{tikzpicture}[every node/.style={font=\small},dot/.style={circle,draw=black!55,fill=white,inner sep=1.35pt},sq/.style={circle,draw=NavyBlue,fill=NavyBlue,inner sep=1.7pt}]
% integers
\foreach \j in {1,...,27} {\node[dot] at (0.36*\j,0) {};}
\foreach \j in {1,4,9,16,25} {\node[sq] at (0.36*\j,0) {}; \node[NavyBlue] at (0.36*\j,0.36) {$\j$};}
\node at (0.36*28.6,0) {$\cdots$};
\node[left] at (0,0) {$\N$};
% levels
\begin{scope}[shift={(0.36,-1.1)}]
\draw[black!55] (0,0)--(9.36,0);
\draw[line width=2.6pt,NavyBlue] (0.07,0)--(4.68,0);
\fill[NavyBlue] (4.68,0) circle (2.3pt);
\draw[NavyBlue,fill=white,thick] (0,0) circle (2.1pt);
\draw[black!55,fill=black!55] (9.36,0) circle (1.4pt);
\node[below=3pt] at (0,0) {$0$};
\node[below=3pt] at (4.68,0) {$\frac12$};
\node[below=3pt] at (9.36,0) {$1$};
\node[left] at (-0.36,0) {$I$};
\end{scope}
\end{tikzpicture}
\caption{The closure of the set of all squares in $X$. It consists of the squares and the levels $r\le\frac12$.}
\label{fig:squares}
\end{figure}

\emph{Closures.} The closure of a set $D$ of positive integers consists of $D$ and all levels $r\le e(D)$, see Figure~\ref{fig:squares}. Indeed, let $W$ be an open set that contains no element of $D$. Then every level
$r\in W$ satisfies $r>e(\N\setminus W)\ge e(D)$. So $W$ is included in the set of all integers outside $D$ and all levels $r>e(D)$. This set is open and contains no element of $D$. So it is the largest open set with this property, that is, the complement of the closure of $D$.

\subsection*{$X$ is not core-compact}
As in~\eqref{eq:H}, we have:
\begin{equation}\label{eq:X}
\fact{If $D\subseteq X$ contains infinitely many integers, then $X$ is the union of open sets $E_1\subseteq E_2\subseteq\cdots$ such that no $E_j$ includes~$D$.}
\end{equation}
Indeed, choose different integers $n_1,n_2,\dots$ in $D$ with $n_k\ge2^k$. The set $\{n_j,n_{j+1},\dots\}$ has exponent $0$, and so the set $E_j=X\setminus\{n_j,n_{j+1},\dots\}$ is open. These sets
increase with $j$, their union is $X$, and $E_j$ does not contain the element $n_j$ of $D$.

Let $G$ be an open set that contains the level $1$. Then $e(\N\setminus G)<1$ by~(b). As $e(\N)=1$, it follows from~\eqref{eq:exponent} that $e(G\cap\N)=1$, and so $G$ contains infinitely many
integers. By~\eqref{eq:X} for $D=G$, the space $X$ has an open cover $E_1\subseteq E_2\subseteq\cdots$ such that no $E_j$ includes $G$. So this cover does not contain finitely many sets that cover $G$. This shows
that the open set $U=X$ and the level $1$ violate the condition in Definition~\ref{def:cc}.

\subsection*{$X$ is a sober $T_1$ space, and its compact subsets are closed}
Let $C$ be a closed subset of $I$, and let $F$ be a finite set of integers. Then $C\cup F$ is closed in $X$. Indeed, the levels in the complement form the open subset $I\setminus C$ of $I$, and the complement misses only finitely many
integers. So all one-point sets are closed, that is, $X$ is a $T_1$ space.

\emph{Compact subsets are closed.} Let $K\subseteq X$ be compact. By~\eqref{eq:compact} and~\eqref{eq:X} it contains only finitely many integers. The set $K\cap I$ is compact in $I$. Indeed, if open
subsets $V_i$ of $I$ cover $K\cap I$, then the open sets $V_i\cup\N$ cover $K$. Finitely many of them cover $K$, and the corresponding sets $V_i$ cover $K\cap I$. As $I$ is a Hausdorff space, $K\cap I$ is closed in $I$. So $K$ consists of a closed
subset of $I$ and finitely many integers, and is closed in $X$.

\emph{$X$ is sober.} A nonempty closed set is \emph{irreducible} if it is not the union of two closed proper subsets, and a space is \emph{sober} if every irreducible closed set is the closure
of exactly one point. As $X$ is a $T_1$ space, we have to show that every irreducible closed set $A$ has only one point. Suppose that $A$ contains an integer $n$. The set $\{n\}$ is both open and
closed, so $A$ is the union of the closed sets $\{n\}$ and $A\setminus\{n\}$, and hence $A=\{n\}$. Suppose now that $A\subseteq I$. If $A$ had two points $r<r'$, then we could choose a number $q$ with $r<q<r'$, and $A$
would be the union of its closed proper subsets $A\cap(0,q]$ and $A\cap[q,1]$. So $A$ has only one point.

There is no conflict with Theorem~\ref{thm:main}, because $X$ is neither Hausdorff nor regular. Indeed, let $V$ and $V'$ be open sets that contain levels. Then $\N\setminus V$ and $\N\setminus V'$ have
exponents less than $1$. By~\eqref{eq:exponent} these two sets do not cover $\N$, and so $V$ and $V'$ have a common integer. Thus different levels do not have disjoint open neighbourhoods, and $X$ is not
Hausdorff. As regular $T_1$ spaces are Hausdorff, $X$ is not regular either.

\subsection*{Why $\Op(X)$ is locally compact: the idea}
For every positive integer $k$ let
\[
F_k=\{k^2+1,k^2+2,\dots,k^2+k\}.
\]
This set has $k$ elements, and all of them are larger than $k^2$. So $s_r(F_k)\le k\cdot k^{-2r}=k^{1-2r}$. For $r=\frac12$ this bound is always $1$, but for $r>\frac12$ it tends to $0$. In the long run, the
levels $r>\frac12$ do not notice if the integers in $F_k$ are missing. This has a consequence for the space $\Op(X)$: when $k$ tends to infinity, the open sets
\[
(\tfrac12,1]\cup(\N\setminus F_k)\qquad\text{converge to}\qquad(\tfrac12,1]\cup\N ,
\]
see Figure~\ref{fig:escape}. This is a special case of Lemma~\ref{lem:escape} below. A convergent sequence and a point to which it converges form a compact set. Lemma~\ref{lem:cantor} gives larger compact families in a similar way.

There is a price: these open sets do not contain the levels $r\le\frac12$. But we can afford it. If a Scott-open family contains an open set $U$, then by~(S2) it also contains a smaller open set that has the same integers as $U$, but only levels from a compact subset of $U\cap I$, see Step~1 below.
In the space $H$ this does not work. There we could only remove the point~$\infty$, and the Scott-open family $\mathcal U_\infty$ contains no set without~$\infty$.

\begin{figure}[ht]
\centering
\begin{tikzpicture}[every node/.style={font=\small},full/.style={circle,draw=NavyBlue,fill=NavyBlue,inner sep=1.45pt},gap/.style={circle,draw=black!50,fill=white,inner sep=1.3pt}]
\newcommand{\levels}[1]{%
\draw[black!55] (8.15,#1)--(10.75,#1);
\draw[line width=2.6pt,NavyBlue] (9.52,#1)--(10.75,#1);
\fill[NavyBlue] (10.75,#1) circle (2.3pt);
\draw[NavyBlue,fill=white,thick] (9.45,#1) circle (2.1pt);
\draw[black!55,fill=white] (8.15,#1) circle (1.7pt);}
\foreach \y/\lo/\hi/\lab in {0/5/6/{k=2},-0.52/10/12/{k=3},-1.04/17/20/{k=4}} {
  \foreach \j in {1,...,24} {\ifnum\j<\lo\node[full] at (0.3*\j,\y) {};\else\ifnum\j>\hi\node[full] at (0.3*\j,\y) {};\else\node[gap] at (0.3*\j,\y) {};\fi\fi}
  \node at (7.62,\y) {$\cdots$};
  \node[left] at (0.05,\y) {$\lab$};
  \levels{\y}
}
\foreach \j in {1,...,24} {\node[full] at (0.3*\j,-1.72) {};}
\node at (7.62,-1.72) {$\cdots$};
\node[left] at (0.05,-1.72) {limit};
\levels{-1.72}
\node at (3.75,0.5) {integers};
\node at (9.45,0.5) {levels};
\node[below=3pt] at (8.15,-1.72) {$0$};
\node[below=3pt] at (9.45,-1.72) {$\frac12$};
\node[below=3pt] at (10.75,-1.72) {$1$};
\end{tikzpicture}
\caption{The open sets $(\frac12,1]\cup(\N\setminus F_k)$ for $k=2,3,4$, and the set $(\frac12,1]\cup\N$ to which they converge. The missing integers move to infinity.}
\label{fig:escape}
\end{figure}
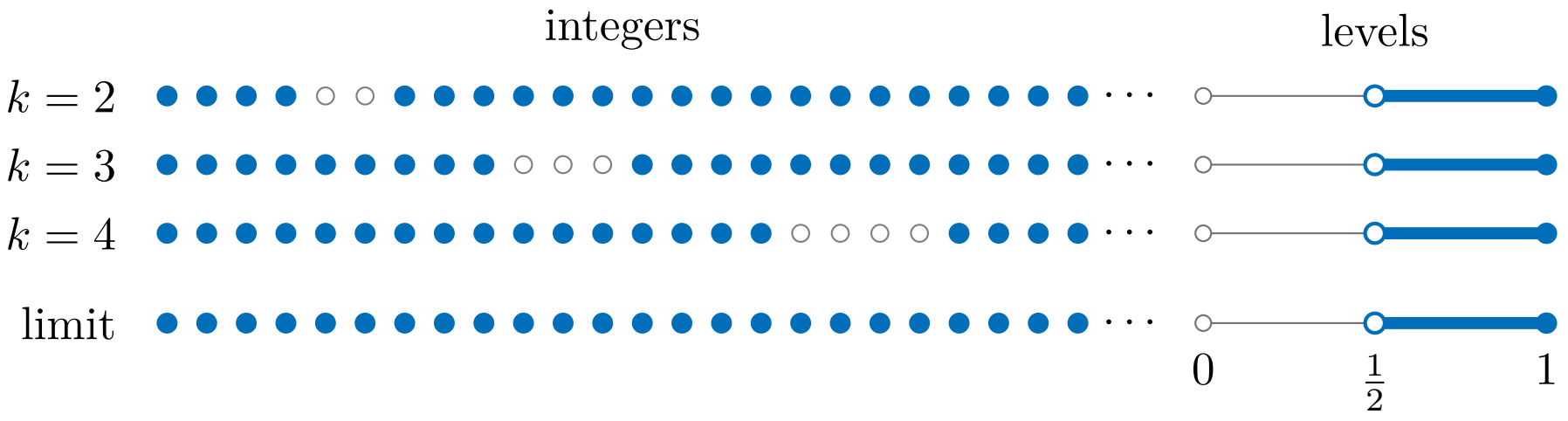

\subsection*{Two lemmas}
In this subsection let $a>0$, and let $R$ be an open subset of $I$ such that every level $r\in R$ satisfies $r>a$. For a set $D$ of positive integers let
\[
R_D=R\cup(\N\setminus D).
\]
This is the set with the levels in $R$ that misses exactly the integers in $D$. By condition~(b) we have:
\begin{equation}\label{eq:RD}
\fact{If $s_r(D)<\infty$ for all $r>a$, then $R_D$ is open in $X$.}
\end{equation}
Indeed, in this case we have $e(D)\le a<r$ for every level $r\in R$.

For every positive integer $m$ let $[m]=\{1,\dots,m\}$. Let $s_a(D)<\infty$, and consider all sets $D'$ of positive integers with
\begin{equation}\label{eq:Dprime}
D'\cap[m]\subseteq D\qquad\text{and}\qquad s_a(D'\setminus[m])\le1 .
\end{equation}
So $D'$ can contain integers that do not belong to $D$, but they must be larger than $m$. We have $s_a(D')\le s_a(D)+1<\infty$, and hence $R_{D'}$ is open by~\eqref{eq:weights} and~\eqref{eq:RD}. Let $\mathcal K_m(D)$ be the family of
all these open sets $R_{D'}$. For large $m$ it contains $R_D$, because $s_a(D\setminus[m])$ tends to $0$ when $m$ grows.

\begin{lemma}\label{lem:escape}
Let $s_a(D)<\infty$, and let $\mathcal S$ be a Scott-open family that contains $R_D$. Then $\mathcal K_m(D)\subseteq\mathcal S$ for all sufficiently large $m$.
\end{lemma}

In the example above we have $a=\frac12$, $R=(\frac12,1]$ and $D=\emptyset$. The set $D'=F_k$ satisfies~\eqref{eq:Dprime} if $k^2\ge m$. So the lemma says that every Scott-open family that contains
$(\frac12,1]\cup\N$ also contains $(\frac12,1]\cup(\N\setminus F_k)$ for all sufficiently large~$k$.

\begin{proof}
Suppose that this is false. Then $\mathcal K_m(D)\not\subseteq\mathcal S$ for infinitely many $m$. So for every $k$ we can choose an integer $m_k\ge2^k$ and a set $D_k$ with
\[
D_k\cap[m_k]\subseteq D,\qquad s_a(D_k\setminus[m_k])\le1\qquad\text{and}\qquad R_{D_k}\notin\mathcal S .
\]
Let $L_k=D_k\setminus[m_k]$. Every $n\in L_k$ is larger than $2^k$. So for $r>a$ we have
\[
\frac1{n^r}=\frac1{n^{r-a}}\cdot\frac1{n^a}\le2^{-k(r-a)}\cdot\frac1{n^a}\quad\text{for all }n\in L_k,\qquad\text{and hence}\quad s_r(L_k)\le2^{-k(r-a)} .
\]
For every positive integer $j$ let $B_j=D\cup L_j\cup L_{j+1}\cup L_{j+2}\cup\cdots$. For $r>a$ we have
\[
s_r(B_j)\le s_r(D)+\sum_{k\ge j}2^{-k(r-a)}<\infty
\]
by~\eqref{eq:weights}, and so $R_{B_j}$ is open by~\eqref{eq:RD}. When $j$ grows, the sets $B_j$ decrease, and the sets $R_{B_j}$ increase. The union of the sets $R_{B_j}$ is $R_D$, because an integer $n\notin D$ does not
belong to $B_j$ if $2^j\ge n$. By~(S2) there is a $j$ with $R_{B_j}\in\mathcal S$. But $D_j\subseteq D\cup L_j\subseteq B_j$, and so $R_{B_j}\subseteq R_{D_j}$. Hence $R_{D_j}\in\mathcal S$ by~(S1). This is a contradiction.
\end{proof}

\begin{lemma}\label{lem:cantor}
If $s_a(D)<\infty$, then the family $\mathcal K_m(D)$ is compact for every positive integer $m$.
\end{lemma}

\begin{proof}
We regard a set of positive integers as a sequence of zeros and ones. So these sets are the points of the Cantor space $\{0,1\}^{\N}$, which is compact. For every set $D'$ and every $k$, the sets $D''$ with $D''\cap[k]=D'\cap[k]$
form a neighbourhood of $D'$. Let $\Delta$ be the collection of all $D'$ with~\eqref{eq:Dprime}.

\emph{$\Delta$ is compact.} It is enough to show that $\Delta$ is closed. Let $D'\notin\Delta$. If $D'\cap[m]\not\subseteq D$, then no set $D''$ with $D''\cap[m]=D'\cap[m]$ belongs to $\Delta$. Otherwise
$s_a(D'\setminus[m])>1$. Then there is a $k>m$ such that already $s_a(D'\cap[k]\setminus[m])>1$, and no set $D''$ with $D''\cap[k]=D'\cap[k]$ belongs to $\Delta$. So $D'$ has a neighbourhood that contains no element of $\Delta$.

\emph{The map $D'\mapsto R_{D'}$ from $\Delta$ to $\Op(X)$ is continuous.} Let $D'\in\Delta$, and let $\mathcal S$ be a Scott-open family that contains $R_{D'}$. As $s_a(D')<\infty$, we can apply Lemma~\ref{lem:escape} to $D'$ instead of $D$. It gives a $k\ge m$ with
$\mathcal K_k(D')\subseteq\mathcal S$. If $D''\in\Delta$ satisfies $D''\cap[k]=D'\cap[k]$, then $D''\cap[k]\subseteq D'$ and $s_a(D''\setminus[k])\le s_a(D''\setminus[m])\le1$. Hence $R_{D''}\in\mathcal K_k(D')\subseteq\mathcal S$.

The family $\mathcal K_m(D)$ is the image of $\Delta$ under this map, and continuous images of compact sets are compact.
\end{proof}

\subsection*{$\Op(X)$ is locally compact}
Let $\mathcal S$ be a Scott-open family and $U\in\mathcal S$. We look for a compact neighbourhood $\mathcal K$ of $U$ in $\Op(X)$ with $\mathcal K\subseteq\mathcal S$.

\step{1}{the levels}
We proceed as in the proof of Proposition~\ref{prop:easy}, but only for the levels. The interval $I$ is locally compact. So $U\cap I$ is the union of the sets $\inn_I(K)$, where $K$ runs through the compact subsets of
$U\cap I$ and $\inn_I(K)$ is the interior of $K$ in $I$. Now we add the integers in $U$. The sets
\[
\inn_I(K)\cup(U\cap\N)
\]
are open in $X$, because their levels belong to $U$ and they miss the same integers as $U$. They form a directed collection, because $\inn_I(K)\cup\inn_I(K')\subseteq\inn_I(K\cup K')$, and their union is $U$. By~(S2) one of them belongs to
$\mathcal S$. We fix such a set $K$ and write $R=\inn_I(K)$. Then $R\cup(U\cap\N)\in\mathcal S$.

\step{2}{the exponent}
If $R$ is not empty, let $a=\inf R$. If $R$ is empty, let $a=2$ (any number $a>1$ would do). For example, if $K=[\frac13,1]$, then $R=(\frac13,1]$ and $a=\frac13$. We need two facts:
\begin{gather}
\fact{We have $a>0$, and every level $r\in R$ satisfies $r>a$.}\label{eq:a}\\
\fact{If an open set $W\subseteq X$ includes $K$, then $s_a(\N\setminus W)<\infty$.}\label{eq:finite}
\end{gather}
Both are clear if $R$ is empty, because $s_2(\N)<\infty$. Now suppose that $R$ is not empty. The number $a=\inf R$ belongs to the closure of $R$ in the real line. The compact set $K$ is closed in the real line, and it includes $R$. Hence $a\in K$, and in particular $a$ is a level.

For~\eqref{eq:a}, it remains to show that $a\notin R$. But if $a\in R$, then $R$ also contains levels less than $a$, because $R$ is open in $I$ and $a>0$. This is impossible, because $a=\inf R$. For~\eqref{eq:finite}, let $W$ be an open set that includes $K$. Then $a$ is a
level in $W$. So $e(\N\setminus W)<a$ by~(b), and hence $s_a(\N\setminus W)<\infty$.

\step{3}{the compact family}
By~\eqref{eq:a} we can apply the two lemmas to $a$ and $R$. Let $D=\N\setminus U$ be the set of the integers that $U$ misses. Then $s_a(D)<\infty$ by~\eqref{eq:finite}, and $R_D=R\cup(U\cap\N)\in\mathcal S$. By Lemma~\ref{lem:escape} we have
$\mathcal K_m(D)\subseteq\mathcal S$ for all sufficiently large $m$. As $s_a(D)$ is finite, we also have $s_a(D\setminus[m])<1$ for large $m$. We fix an $m$ with both properties and define
\begin{align*}
\mathcal K&=\{W\in\Op(X):R\subseteq W,\ U\cap[m]\subseteq W,\ s_a(\N\setminus(W\cup[m]))\le1\},\\
\mathcal G&=\{W\in\Op(X):K\subseteq W,\ U\cap[m]\subseteq W,\ s_a(\N\setminus(W\cup[m]))<1\}.
\end{align*}
Then $U\in\mathcal G$, because $K\subseteq U$ and $\N\setminus(U\cup[m])=D\setminus[m]$. Moreover, $\mathcal G\subseteq\mathcal K$, because $R\subseteq K$. In Step~4 we show that $\mathcal G$ is Scott-open. So $\mathcal K$ is a
neighbourhood of~$U$.

To see that $\mathcal K$ is compact and included in $\mathcal S$, we compare it with $\mathcal K_m(D)$. Let $D'=\N\setminus W$ be the set of the integers that an open set $W$ misses. Then the last two conditions in the definition of
$\mathcal K$ say that $D'$ satisfies~\eqref{eq:Dprime}. Indeed, $U\cap[m]\subseteq W$ means that $D'\cap[m]\subseteq D$, and $\N\setminus(W\cup[m])=D'\setminus[m]$. So $\mathcal K_m(D)$ consists of those $W\in\mathcal K$ that have no other levels than those in $R$. Moreover, every $W\in\mathcal K$ includes a member of $\mathcal K_m(D)$, namely $R_{D'}=R\cup(W\cap\N)$. By~(S1), a Scott-open family that contains $R_{D'}$
also contains $W$. Therefore:
\begin{equation}\label{eq:Km}
\fact{Scott-open families that cover $\mathcal K_m(D)$ also cover $\mathcal K$.}
\end{equation}
This has two consequences.
\begin{itemize}[beginpenalty=10000]
\item $\mathcal K\subseteq\mathcal S$, because $\mathcal K_m(D)\subseteq\mathcal S$.
\item $\mathcal K$ is compact. Indeed, let Scott-open families cover $\mathcal K$. By Lemma~\ref{lem:cantor} finitely many of them cover the smaller family $\mathcal K_m(D)$, and by~\eqref{eq:Km} these cover~$\mathcal K$.
\end{itemize}

\step{4}{$\mathcal G$ is Scott-open}
Property~(S1) holds, because the three conditions in the definition of $\mathcal G$ remain true when $W$ becomes larger. For~(S2), let $W\in\mathcal G$ be the union of a directed collection of open sets. The intersections of these sets with $I$ are open in $I$ by~(a), and they form a directed collection that covers the compact set $K$. By~\eqref{eq:compact} a member $V$ of the original collection includes~$K$. By~\eqref{eq:finite} the
number $s_a(\N\setminus V)$ is finite, and so $s_a(\N\setminus(V\cup[k]))$ tends to $0$ when $k$ grows. As $s_a(\N\setminus(W\cup[m]))<1$, there is a $k\ge m$ with
\[
s_a(\N\setminus(W\cup[m]))+s_a(\N\setminus(V\cup[k]))<1 .
\]
The set $W\cap[k]$ is finite, and the collection is directed. So it has a member $V'$ that includes $V$ and $W\cap[k]$. We show that $V'\in\mathcal G$. We have $K\subseteq V\subseteq V'$ and $U\cap[m]\subseteq W\cap[k]\subseteq V'$. Now let $n>m$ be an integer that
$V'$ misses. Then $n\notin V$, because $V\subseteq V'$. If $n\notin W$, then $n\in\N\setminus(W\cup[m])$. If $n\in W$, then $n>k$, because $V'$ includes $W\cap[k]$, and so $n\in\N\setminus(V\cup[k])$. Therefore
\[
s_a(\N\setminus(V'\cup[m]))\le s_a(\N\setminus(W\cup[m]))+s_a(\N\setminus(V\cup[k]))<1,\quad\text{and so }V'\in\mathcal G .
\]

So $\mathcal K$ is a compact neighbourhood of $U$ with $\mathcal K\subseteq\mathcal S$. This proves Theorem~\ref{thm:counter}.\hfill\qedsymbol

\section{A countable counterexample}\label{sec:countable}

The space $X$ from Section~\ref{sec:counter} is uncountable. To get a countable example, we would like to remove the irrational levels. But the rational levels do not form a locally compact space, and then Step~1 of Section~\ref{sec:counter}
fails. Therefore we first allow fewer open sets: the levels in an open set shall always form an interval $(t,1]$. Such an interval is determined by the rational numbers in it, and so we can then remove the irrational levels.

A space is a \emph{$T_0$ space} if for any two different points there is an open set that contains exactly one of them.

\begin{proposition}\label{prop:countable}
There is a countable $T_0$ space $Y$ that is not core-compact, although $\Op(Y)$ is locally compact.
\end{proposition}

\subsection*{The space $Y$}
Let $X'$ be the space with the same points as $X$ whose open subsets are the sets
\begin{equation}\label{eq:openY}
(t,1]\cup(\N\setminus D)\qquad\text{with }0\le t\le1,\ D\subseteq\N\ \text{and}\ e(D)\le t .
\end{equation}
Such a set misses exactly the levels $r\le t$ and the integers in $D$. It is also open in $X$, because $(t,1]$ is open in $I$ and every level $r>t$ satisfies $e(D)\le t<r$. Let $Y$ be the subspace of $X'$ that consists of all positive integers and all rational levels.

\emph{The sets~\eqref{eq:openY} form a topology.} We get the empty set for $t=1$ and $D=\N$, because $e(\N)=1$, and we get the whole space for $t=0$ and $D=\emptyset$. For the intersection of two such sets, and for the union of a nonempty collection of them, we have
\begin{align*}
\bigl((t,1]\cup(\N\setminus D)\bigr)\cap\bigl((t',1]\cup(\N\setminus D')\bigr)&=(\max\{t,t'\},1]\cup\bigl(\N\setminus(D\cup D')\bigr),\\
\bigcup_i\bigl((t_i,1]\cup(\N\setminus D_i)\bigr)&=(\inf_it_i,1]\cup\Bigl(\N\setminus\bigcap_iD_i\Bigr).
\end{align*}
The first set is open, because $e(D\cup D')=\max\{e(D),e(D')\}\le\max\{t,t'\}$ by~\eqref{eq:exponent}. The second set is open, because the exponent of $\bigcap_iD_i$ is at most $e(D_i)\le t_i$ for every $i$, and hence at most $\inf_it_i$.

\emph{$Y$ is a countable $T_0$ space.} Clearly $Y$ is countable. Every set of integers is open, because $e(D)\le1$ for every $D$, and so we can take $t=1$ in~\eqref{eq:openY}. So if one of two points is an integer $n$, then the open set $\{n\}$ contains exactly one of
them. If $q<q'$ are two rational levels, then the set $(q,1]\cup\N$ is open in $X'$, and it contains $q'$, but not $q$.

\emph{$Y$ is not core-compact.} We argue as for $X$. Let $G$ be an open subset of $Y$ that contains the level $1$. Then $G=V\cap Y$ for a set $V=(t,1]\cup(\N\setminus D)$ as in~\eqref{eq:openY}. As $V$ contains the level $1$, we have $t<1$, and so $e(D)<1$. As $e(\N)=1$, it follows
from~\eqref{eq:exponent} that $e(\N\setminus D)=1$. Finite sets have exponent $0$, and so $G$ contains infinitely many integers. We choose different integers $n_1,n_2,\dots$ in $G$ with $n_k\ge2^k$. The set $\{n_j,n_{j+1},\dots\}$ has exponent $0$, and so the set
$E_j=Y\setminus\{n_j,n_{j+1},\dots\}$ is open in $Y$, as we see for $t=0$ in~\eqref{eq:openY}. These sets increase with $j$, and their union is $Y$, but no $E_j$ includes $G$. So the open set $U=Y$ and the level $1$ violate the condition in Definition~\ref{def:cc}.

\subsection*{A lemma about two maps}
To show that $\Op(Y)$ is locally compact, we shall compare it with $\Op(X)$. We use a lemma that we need again in Section~\ref{sec:lsc}. It is about partially ordered sets in which every directed subset has a supremum.
Directed subsets and the Scott topology are defined as for $\Op(X)$, with the order instead of inclusion and suprema instead of unions.

A map $\varphi$ between two such sets \emph{preserves directed suprema} if it maps the supremum of every directed set to the supremum of the image of this set. Such a map also preserves the order. Indeed, if $w\le w'$, then $w'$ is the supremum
of the directed set $\{w,w'\}$. So $\varphi(w')$ is the supremum of $\{\varphi(w),\varphi(w')\}$, and hence $\varphi(w)\le\varphi(w')$. Therefore $\varphi$ is continuous, for the same reason as the maps~\eqref{eq:maps}: if $\mathcal S$ is
Scott-open, then the set $\varphi^{-1}(\mathcal S)$ also has the properties~(S1) and~(S2).

In the following lemma, $\varphi$ describes the elements of $P$ by elements of $Q$. The map $\psi$ turns the description $\varphi(w)$ back into an element of $P$, which may be smaller than $w$.

\begin{lemma}\label{lem:transfer}
Let $P$ and $Q$ be partially ordered sets in which every directed subset has a supremum, with their Scott topologies. Let $\varphi\colon P\to Q$ and $\psi\colon Q\to P$ be maps that preserve directed suprema, and suppose that
\[
\psi(\varphi(w))\le w\quad\text{for all }w\in P .
\]
Let $Q$ be locally compact, let $\mathcal S\subseteq P$ be Scott-open, and let $u\in P$ be an element with $\psi(\varphi(u))\in\mathcal S$. Then $u$ has a compact neighbourhood that is included in $\mathcal S$.
\end{lemma}

In particular, if $\psi(\varphi(w))=w$ for all $w\in P$, then $P$ is locally compact, because then the lemma applies to every Scott-open set $\mathcal S$ and every $u\in\mathcal S$. This special case is well known: retracts of locally compact spaces are locally compact, see~\cite[Proposition~4.10.33]{GL}.

\begin{proof}
We go from $P$ to $Q$ with $\varphi$, find a compact neighbourhood there, and go back with $\psi$. The set $\psi^{-1}(\mathcal S)$ is Scott-open and contains $\varphi(u)$. As $Q$ is locally compact, $\varphi(u)$ has a compact neighbourhood
$\mathcal K$ with $\mathcal K\subseteq\psi^{-1}(\mathcal S)$. Let $\mathcal K'$ be the set of all $w\in P$ with $w\ge\psi(v)$ for some $v\in\mathcal K$. This set has the properties that we want:
\begin{itemize}
\item $\mathcal K'\subseteq\mathcal S$ by~(S1), because $\psi(\mathcal K)\subseteq\mathcal S$.
\item $\mathcal K'$ is a neighbourhood of $u$. Indeed, the set $\varphi^{-1}(\inn(\mathcal K))$ is Scott-open and contains $u$. If $w$ belongs to this set, then $\varphi(w)\in\mathcal K$ and $w\ge\psi(\varphi(w))$, and so $w\in\mathcal K'$.
\item $\mathcal K'$ is compact. Indeed, let Scott-open sets cover $\mathcal K'$. The set $\psi(\mathcal K)$ is compact, because $\psi$ is continuous, and it is included in $\mathcal K'$. So finitely many of the Scott-open sets cover
$\psi(\mathcal K)$, and by~(S1) these cover $\mathcal K'$.\qedhere
\end{itemize}
\end{proof}

\subsection*{$\Op(Y)$ is locally compact}
We first show that we can replace $Y$ by $X'$. The open subsets of $Y$ are the sets $V\cap Y$, where $V$ is open in $X'$. Let $V$ and $V'$ be open in $X'$ with $V\cap Y\subseteq V'\cap Y$. We claim that $V\subseteq V'$. All integers belong to $Y$, and so $V'$ contains all integers in $V$. By~\eqref{eq:openY}
the levels in $V$ and $V'$ form intervals $(t,1]$ and $(t',1]$. If $t<t'$, then there is a rational number $q$ with $t<q<t'$. But then $q$ belongs to $V\cap Y$ and not to $V'$, a contradiction. So $t\ge t'$, and $V'$ also contains all levels in $V$.

Therefore $V\mapsto V\cap Y$ is a bijection from $\Op(X')$ to $\Op(Y)$ that preserves inclusions in both directions. The Scott topology depends only on the inclusions between the open sets. So it is enough to show that $\Op(X')$ is locally compact.

As every open subset of $X'$ is open in $X$, we can consider the maps
\begin{align*}
\varphi\colon\Op(X')\to\Op(X),&\qquad\varphi(V)=V,\\
\psi\colon\Op(X)\to\Op(X'),&\qquad\psi(W)=\text{the interior of }W\text{ in }X'.
\end{align*}
Then $\psi(\varphi(V))=V$ for all $V\in\Op(X')$, and $\varphi$ preserves directed unions.

\emph{The map $\psi$ also preserves directed unions.} Let $W$ be the union of a directed collection of open subsets $W_i$ of $X$. Clearly $\psi(W_i)\subseteq\psi(W)$ for every $i$. So we have to show that every point of $\psi(W)$ belongs to
some $\psi(W_i)$. For an integer $n\in\psi(W)$ this is true, because $n$ belongs to some $W_i$, and $\{n\}$ is open in $X'$.

Now let $r\in\psi(W)$ be a level. Then $W$ includes a set~\eqref{eq:openY} that contains $r$, and hence an interval $(t_0,1]$ with $t_0<r$. Choose a number $t$ with $t_0<t<r$. Then $W$ includes the compact interval $[t,1]$. The sets $W_i\cap I$ are open
in $I$, and they form a directed collection that covers $[t,1]$. By~\eqref{eq:compact} there is an $i$ with $[t,1]\subseteq W_i$. In particular, $W_i$ contains the level $t$, and so $e(\N\setminus W_i)<t$ by~(b). Hence the set
\[
(t,1]\cup(W_i\cap\N)
\]
is open in $X'$. It contains $r$ and is included in $W_i$. Therefore $r\in\psi(W_i)$.

We have shown in Section~\ref{sec:counter} that $\Op(X)$ is locally compact. So $\Op(X')$ is locally compact by Lemma~\ref{lem:transfer} with $P=\Op(X')$ and $Q=\Op(X)$. This completes the proof of Proposition~\ref{prop:countable}.\hfill\qedsymbol

\medskip
The space $Y$ is neither a $T_1$ space nor sober. By~\eqref{eq:openY} the closed subsets of $Y$ that contain no integers are the sets of all rational levels $q\le t$, where $0\le t\le1$. In particular, the closure of a rational level $q$ consists
of all rational levels $q'\le q$. So $Y$ is not a $T_1$ space. Now let $t\in I$ be irrational, and let $A$ be the set of all rational levels $q<t$. This set is not empty, and it is closed, because $t$ is irrational. For any two closed subsets of $A$, one of them includes the other. So $A$ is
irreducible. But $A$ is not the closure of a point. Such a point would belong to $A$, and so it would be a rational level $q<t$. But $A$ also contains the rational levels between $q$ and $t$, and they do not belong to the closure of $q$.

By~(A) in Section~\ref{sec:question}, the space $Y$ is not first-countable, although it is countable.

\section{Lower semicontinuous functions}\label{sec:lsc}

Let $X$ again be an arbitrary space. For a function $g$ from $X$ to $[0,\infty]$ and a real number $s\ge0$ let $\{g>s\}$ be the set of all $x\in X$ with $g(x)>s$. The function $g$ is \emph{lower semicontinuous} if all these
sets are open. Let $\mathcal L(X)$ be the set of all lower semicontinuous functions from $X$ to $[0,\infty]$, with the pointwise order and its Scott topology, see Section~\ref{sec:countable}.

When is this space locally compact? This is the second question of Goubault-Larrecq from the introduction. If $X$ is core-compact, then $\mathcal L(X)$ is locally compact, see~\cite[Example~2.1]{GLJ}, and if $\mathcal L(X)$ is locally compact, then so is $\Op(X)$, as we shall see below. For all spaces in the classes (A) and~(B)
of Section~\ref{sec:question}, all three properties are therefore equivalent, see also~\cite[Remark~3.B]{GLr}. We show that the second implication can be reversed for every space.

\begin{proposition}\label{prop:lsc}
For every space $X$, the space $\mathcal L(X)$ is locally compact if and only if $\Op(X)$ is locally compact.
\end{proposition}

Together with Theorem~\ref{thm:main} this gives the following result.

\begin{corollary}\label{cor:lsc}
Let $X$ be a Hausdorff space or a regular space. Then $\mathcal L(X)$ is locally compact if and only if $X$ is locally compact.
\end{corollary}

The first implication cannot be reversed: by Theorem~\ref{thm:counter} and Proposition~\ref{prop:lsc} there is a space $X$ that is not core-compact, although $\mathcal L(X)$ is locally compact.

We now prove Proposition~\ref{prop:lsc}. Suprema in $\mathcal L(X)$ are formed pointwise. Indeed, let $g$ be the pointwise supremum of functions $g_i\in\mathcal L(X)$. Then
\begin{equation}\label{eq:sup}
\{g>s\}=\bigcup_i\,\{g_i>s\}\qquad\text{for all }s\ge0,
\end{equation}
because $g(x)>s$ if and only if $g_i(x)>s$ for some $i$. So $g$ belongs to $\mathcal L(X)$.

For an open set $V\subseteq X$ let $\chi_V$ be the function with the value $1$ on $V$ and the value $0$ elsewhere. If $t>0$, then the function $t\chi_V$ belongs to $\mathcal L(X)$, because $\{t\chi_V>s\}$ is equal to $V$ for $s<t$, and
empty for $s\ge t$. If $V$ is the union of a nonempty collection of open sets $V_i$, then
\begin{equation}\label{eq:chi}
t\chi_V=\sup_i\,t\chi_{V_i},
\end{equation}
because both sides have the value $t$ on $V$ and the value $0$ elsewhere.

\subsection*{From $\mathcal L(X)$ to $\Op(X)$}
The maps
\[
\varphi\colon\Op(X)\to\mathcal L(X),\ \ V\mapsto\chi_V,\qquad\text{and}\qquad\psi\colon\mathcal L(X)\to\Op(X),\ \ g\mapsto\{g>0\},
\]
preserve directed suprema by~\eqref{eq:chi} for $t=1$ and by~\eqref{eq:sup} for $s=0$. Moreover, $\psi(\varphi(V))=\{\chi_V>0\}=V$ for every open set $V$. So if $\mathcal L(X)$ is locally compact, then $\Op(X)$ is locally compact by Lemma~\ref{lem:transfer} with $P=\Op(X)$ and $Q=\mathcal L(X)$. This half is due to Goubault-Larrecq.

\subsection*{From $\Op(X)$ to $\mathcal L(X)$}
Let $\Op(X)$ be locally compact. Let $\mathcal S\subseteq\mathcal L(X)$ be Scott-open and $g\in\mathcal S$. We look for a compact neighbourhood of $g$ that is included in $\mathcal S$. The idea is to replace functions by step functions with
finitely many values. Such a step function is given by finitely many open sets.

\begin{figure}[ht]
\centering
\begin{tikzpicture}[xscale=1.12,yscale=0.98,every node/.style={font=\small}]
\foreach \t/\l in {0.9/1,1.6/2,2.4/3} {\draw[black!45,densely dashed] (0,\t)--(9,\t); \node[left] at (0,\t) {$t_\l$};}
\draw[black!70] (0,0)--(9,0);
\draw[black!70] (0,0)--(0,3.35);
\node[left] at (0,0) {$0$};
\node[right] at (9,0) {$X$};
\draw[thick,black!75] plot[domain=0:9,samples=140,smooth] (\x,{0.5+2.6*exp(-((\x-3)/1.5)^2)+1.7*exp(-((\x-6.7)/1.1)^2)});
\node at (3.95,2.85) {$h$};
\begin{scope}[NavyBlue,line width=2pt]
\draw (0,0)--(0.948,0);
\draw (0.948,0.9)--(1.609,0.9);
\draw (1.609,1.6)--(2.16,1.6);
\draw (2.16,2.4)--(3.841,2.4);
\draw (3.841,1.6)--(4.408,1.6);
\draw (4.408,0.9)--(5.931,0.9);
\draw (5.931,1.6)--(7.426,1.6);
\draw (7.426,0.9)--(8.023,0.9);
\draw (8.023,0)--(9,0);
\end{scope}
\node[NavyBlue] at (3,2.13) {$h_F$};
\end{tikzpicture}
\caption{A function $h$ (thin) and the step function $h_F$ (thick) for $F=\{t_1,t_2,t_3\}$. Here $X$ is an interval. At a jump, $h_F$ has the smaller of the two values.}
\label{fig:steps}
\end{figure}
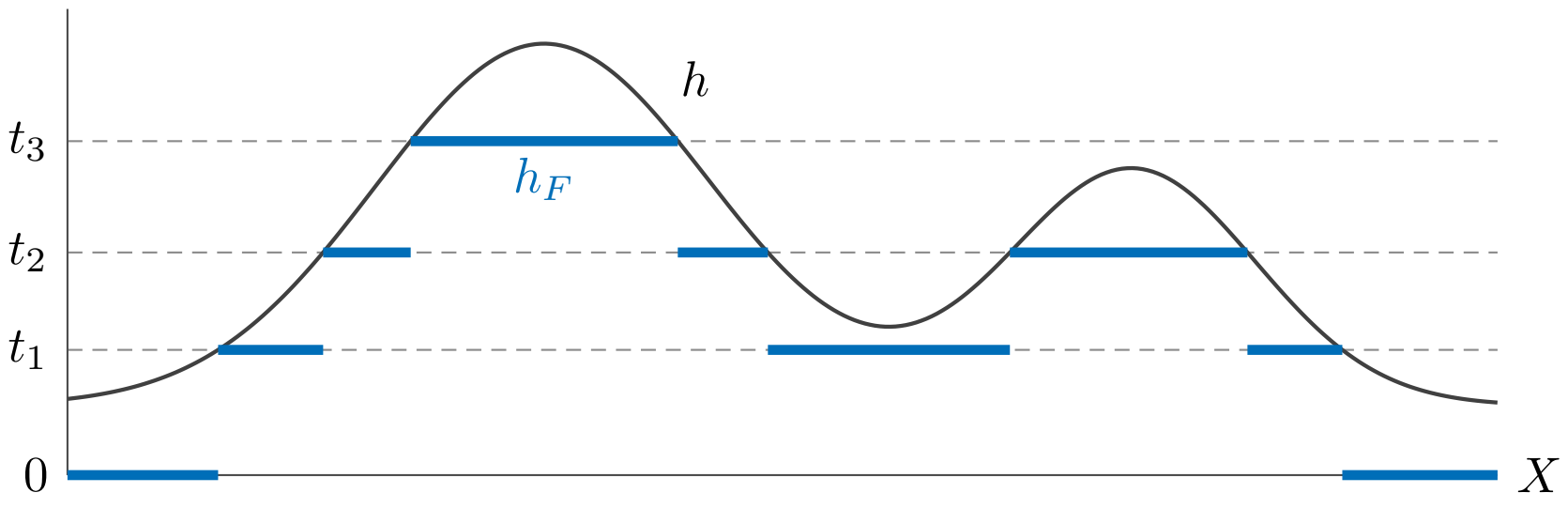

\step{1}{step functions}
Let $F$ be a nonempty finite set of positive real numbers. For $h\in\mathcal L(X)$ let
\[
h_F=\max_{t\in F}\,t\chi_{\{h>t\}} .
\]
This function belongs to $\mathcal L(X)$ by~\eqref{eq:sup}. Its value $h_F(x)$ is the largest $t\in F$ with $t<h(x)$, or $0$ if there is no such $t$, see Figure~\ref{fig:steps}. For example, if $F=\{1,2,5\}$ and $h(x)=3$, then $h_F(x)=2$. In
particular, $h_F\le h$.

If $F\subseteq F'$, then $g_F\le g_{F'}$. So the functions $g_F$, for all nonempty finite sets $F$ of positive real numbers, form a directed set, because $g_F$ and $g_{F'}$ are at most $g_{F\cup F'}$. The supremum of this set is $g$. Indeed, let $x\in X$ and $0\le s<g(x)$. We can choose a real
number $t$ with $s<t<g(x)$, and for $F=\{t\}$ we get $g_F(x)=t>s$. By~(S2) there is an $F$ with $g_F\in\mathcal S$. We fix this $F$.

Let $\Op(X)^F$ be the set of all tuples $(V_t)_{t\in F}$ of open sets $V_t\subseteq X$, with the componentwise order and its Scott topology. Suprema in $\Op(X)^F$ are formed componentwise, by taking the union in every component. Consider the maps
\begin{align*}
\varphi\colon\mathcal L(X)\to\Op(X)^F,&\qquad\varphi(h)=\bigl(\{h>t\}\bigr)_{t\in F},\\
\psi\colon\Op(X)^F\to\mathcal L(X),&\qquad\psi\bigl((V_t)_{t\in F}\bigr)=\max_{t\in F}\,t\chi_{V_t}.
\end{align*}
The map $\varphi$ preserves directed suprema by~\eqref{eq:sup}. So does $\psi$: if a tuple is the supremum of the tuples $(V_t^i)_{t\in F}$, then by~\eqref{eq:chi}
\[
\max_{t\in F}\,t\chi_{\bigcup_iV_t^i}=\max_{t\in F}\,\sup_i\,t\chi_{V_t^i}=\sup_i\,\max_{t\in F}\,t\chi_{V_t^i} .
\]
Moreover, $\psi(\varphi(h))=h_F\le h$ for all $h\in\mathcal L(X)$, and $\psi(\varphi(g))=g_F\in\mathcal S$. So if $\Op(X)^F$ is locally compact, then Lemma~\ref{lem:transfer} with $P=\mathcal L(X)$, $Q=\Op(X)^F$ and $u=g$ gives the compact
neighbourhood of $g$ that we want.

\step{2}{tuples of open sets}
We show that $\Op(X)^F$ is locally compact for every nonempty finite set $F$ of positive real numbers. We use induction on the number of elements of $F$. If $F$ has only one element, then $\Op(X)^F=\Op(X)$ is locally compact by assumption. Otherwise we split off one element $t$ of $F$, and we write $\Op(X)^F=\Op(X)\times M$ with
$M=\Op(X)^{F\setminus\{t\}}$. By induction, $M$ is locally compact. The product of two locally compact spaces is locally compact, because the product of two compact neighbourhoods is a compact neighbourhood. So it is enough to show that the Scott topology of $\Op(X)\times M$ is the product of the two Scott topologies.

In general, the Scott topology of a product can have more open sets than the product topology. But if one of the two factors is locally compact, then the two topologies are equal. Both facts are well known, see~\cite[Theorem~II-4.13]{GHK}. We need the second one for $P=\Op(X)$ and $Q=M$, and we include the short proof.

\begin{lemma}\label{lem:product}
Let $P$ and $Q$ be partially ordered sets in which every directed subset has a supremum, with their Scott topologies. If $P$ is locally compact, then the Scott topology of $P\times Q$ with the componentwise order is the product topology.
\end{lemma}

\begin{proof}
Let the pairs $(w_i,v_i)$ form a directed subset of $P\times Q$. Then the elements $w_i$ form a directed set, and so do the elements $v_i$. The supremum of the pairs is $(\sup_iw_i,\sup_iv_i)$. So the projections from $P\times Q$ to $P$ and to $Q$ preserve directed suprema, and hence they are continuous, see Section~\ref{sec:countable}. Therefore every open set of the product topology is Scott-open.

Conversely, let $\mathcal T\subseteq P\times Q$ be Scott-open, and let $(p,q)\in\mathcal T$. We look for Scott-open sets $\mathcal U\subseteq P$ and $\mathcal V\subseteq Q$ with $(p,q)\in\mathcal U\times\mathcal V\subseteq\mathcal T$. The map
$w\mapsto(w,q)$ from $P$ to $P\times Q$ preserves directed suprema. So the set of all $w\in P$ with $(w,q)\in\mathcal T$ is Scott-open, and it contains~$p$. As $P$ is locally compact, this set includes a compact neighbourhood $\mathcal K$ of $p$. Let
\[
\mathcal U=\inn(\mathcal K)\qquad\text{and}\qquad\mathcal V=\{v\in Q:(w,v)\in\mathcal T\text{ for all }w\in\mathcal K\}.
\]
Then $p\in\mathcal U$, and $q\in\mathcal V$ by the choice of $\mathcal K$. Moreover, $\mathcal U\times\mathcal V\subseteq\mathcal T$, because $\mathcal U\subseteq\mathcal K$.

It remains to show that $\mathcal V$ is Scott-open. The argument is the same as for Lemma~\ref{lem:all}, with the letters $V$ and $W$ exchanged. Property~(S1) holds, because $v\le v'$ implies $(w,v)\le(w,v')$. For~(S2), let $v\in\mathcal V$ be the supremum of a directed set of elements $v_i\in Q$. The sets
\[
\mathcal W_i=\{w\in P:(w,v_i)\in\mathcal T\}
\]
are Scott-open, as above, and they form a directed collection, because they grow with $v_i$. They cover $\mathcal K$. Indeed, if $w\in\mathcal K$, then $(w,v)\in\mathcal T$ is the supremum of the pairs $(w,v_i)$, and by~(S2) one of them belongs to $\mathcal T$. Now
\eqref{eq:compact} gives an $i$ with $\mathcal K\subseteq\mathcal W_i$. This means that $v_i\in\mathcal V$.
\end{proof}

So $\Op(X)^F$ is locally compact, and Step~1 gives the compact neighbourhood of $g$ that we want. This completes the proof of Proposition~\ref{prop:lsc}.\hfill\qedsymbol

\subsection*{Addition}
In the supplements to~\cite{GL}, Goubault-Larrecq also asked for which spaces $X$ the space $\mathcal L(X)$ is a \emph{topological cone} in the sense of Keimel~\cite{K}. In a topological cone, addition and multiplication by real numbers $r\ge0$ are continuous. On $\mathcal L(X)$ this multiplication is always continuous, see~\cite[Example~2.1]{GLJ}. So the question is for which spaces $X$ the map
\[
\mathcal L(X)\times\mathcal L(X)\to\mathcal L(X),\qquad(g,h)\mapsto g+h,
\]
is continuous, where the left-hand side has the product topology. Here $g+h$ is the pointwise sum, and a sum is $\infty$ if one of the two numbers is~$\infty$. If $X$ is core-compact, then addition is continuous, see again~\cite[Example~2.1]{GLJ}. We show that it is enough that $\Op(X)$ is locally compact. This is only a partial answer, because the condition is not necessary, see Remark~\ref{rem:irrational}.

\begin{corollary}\label{cor:add}
Let $X$ be a space such that $\Op(X)$ is locally compact. Then addition $\mathcal L(X)\times\mathcal L(X)\to\mathcal L(X)$ is continuous for the product topology on $\mathcal L(X)\times\mathcal L(X)$.
\end{corollary}

By Theorem~\ref{thm:counter}, this includes spaces $X$ that are not core-compact.

\begin{proof}
\emph{The sum of two functions $g,h\in\mathcal L(X)$ belongs to $\mathcal L(X)$.} We have to show that the set $\{g+h>s\}$ is open for every real number $s\ge0$. Let $x$ be a point of this set. We look for an open set that contains $x$ and is included in $\{g+h>s\}$. If $g(x)>s$ or $h(x)>s$, then we can take $\{g>s\}$ or $\{h>s\}$. Otherwise $g(x)\le s$ and $h(x)\le s$. As $g(x)+h(x)>s$, we can choose a real number $a$ with
\[
s-h(x)<a<g(x) .
\]
Let $b=s-a$. Then $a>0$, because $h(x)\le s$, and $b>0$, because $a<g(x)\le s$. Moreover, $b<h(x)$ and $a+b=s$. So we can take the open set $\{g>a\}\cap\{h>b\}$.

\emph{Addition preserves directed suprema.} Let $(g,h)$ be the supremum of a directed set of pairs $(g_i,h_i)$ in $\mathcal L(X)\times\mathcal L(X)$ with the componentwise order, and let $x\in X$. Suprema are formed pointwise, and so $g(x)$ and $h(x)$ are the suprema of the values $g_i(x)$ and $h_i(x)$. Let $c$ be the supremum of the sums $g_i(x)+h_i(x)$. This is the value at $x$ of the supremum of the functions $g_i+h_i$, and so we have to show that $g(x)+h(x)=c$. Clearly $c\le g(x)+h(x)$. For the other inequality, take two of the pairs, $(g_i,h_i)$ and $(g_j,h_j)$, possibly the same. There is a pair $(g_k,h_k)$ in the directed set that is larger than or equal to both of them. Hence
\[
g_i(x)+h_j(x)\le g_k(x)+h_k(x)\le c .
\]
We take the supremum over all $i$, and then over all $j$, and get $g(x)+h(x)\le c$.

\emph{Conclusion.} By the second part, addition is continuous for the Scott topology of $\mathcal L(X)\times\mathcal L(X)$, see Section~\ref{sec:countable}. By Proposition~\ref{prop:lsc} the space $\mathcal L(X)$ is locally compact. So Lemma~\ref{lem:product} with $P=Q=\mathcal L(X)$ shows that this Scott topology is the product topology.
\end{proof}

\begin{remark}\label{rem:irrational}
The condition in Corollary~\ref{cor:add} is not necessary. Let $X$ be the set of all irrational numbers, as a subspace of the real line. Then addition on $\mathcal L(X)$ is continuous for the product topology, although $\Op(X)$ is not locally compact.
\end{remark}

\begin{proof}
\emph{$\Op(X)$ is not locally compact.} Let $K\subseteq X$ be compact. Then $K$ is closed in the real line. Suppose that $K$ is a neighbourhood of a point of $X$. Then $K$ contains all irrational numbers in an open interval around this point. So $K$ also contains the rational numbers in this interval, because they are limits of irrational numbers in the interval. This is impossible, because all elements of $K$ are irrational. Hence the Hausdorff space $X$ is not locally compact. By Theorem~\ref{thm:main}, $\Op(X)$ is not locally compact either.

\emph{The theorem that we quote.} For a space $Z$, a compact set $K\subseteq Z$ and a real number $s\ge0$ let
\[
[K>s]=\{f\in\mathcal L(Z):f(x)>s\text{ for all }x\in K\}.
\]
The \emph{compact-open topology} on $\mathcal L(Z)$ is the coarsest topology in which all these sets are open. De Brecht, Goubault-Larrecq, Jia and Lyu~\cite[Corollary~13.5]{BGJL} proved: if $Z$ is the intersection of countably many open subsets of a locally compact sober space, then the Scott topology of $\mathcal L(Z)$ is the compact-open topology.

This applies to $X$, which is the intersection of the countably many open subsets $\R\setminus\{q\}$ of $\R$ with $q\in\Q$. It also applies to the disjoint union $X\sqcup X$ of two copies of $X$, which is the intersection of the open subsets $(\R\setminus\{q\})\sqcup(\R\setminus\{q\})$ of $\R\sqcup\R$. Here $\R$ and $\R\sqcup\R$ are locally compact, and they are sober, because they are Hausdorff spaces.

\emph{Pairs of functions.} We show that every Scott-open subset of $\mathcal L(X)\times\mathcal L(X)$ is open in the product topology. A function in $\mathcal L(X\sqcup X)$ is the same as a pair $(g,h)$ of functions in $\mathcal L(X)$, one for each copy of $X$. So $\mathcal L(X\sqcup X)$ and $\mathcal L(X)\times\mathcal L(X)$ with the componentwise order are the same partially ordered set, and they have the same Scott topology. By the theorem for $X\sqcup X$, it is the coarsest topology in which all sets $[C>s]$ are open, where $C\subseteq X\sqcup X$ is compact and $s\ge0$. So it is enough to show that the sets $[C>s]$ are open in the product topology.

Both copies of $X$ are closed in $X\sqcup X$. So $C$ consists of a compact set $K$ in the first copy and a compact set $K'$ in the second, and
\[
[C>s]=[K>s]\times[K'>s] .
\]
By the theorem for $X$, the sets $[K>s]$ and $[K'>s]$ are open in $\mathcal L(X)$. So $[C>s]$ is open in the product topology.

\emph{Addition is continuous.} The first two parts of the proof of Corollary~\ref{cor:add} do not use that $\Op(X)$ is locally compact. So addition is continuous for the Scott topology of $\mathcal L(X)\times\mathcal L(X)$. By the previous part, it is also continuous for the product topology.
\end{proof}

In~\cite[Corollary~13.5]{BGJL} the quoted theorem is proved for all \emph{$\odot$-consonant} spaces. A space is $\odot$-consonant if for every positive integer $n$ the disjoint union of $n$ copies of this space is consonant, as defined in Section~\ref{sec:example}. If $X$ is $\odot$-consonant, then so is $X\sqcup X$, because $n$ copies of $X\sqcup X$ are $2n$ copies of $X$. So the last two parts of the proof show that addition on $\mathcal L(X)$ is continuous for every $\odot$-consonant space $X$. This includes all completely metrizable spaces, see~\cite[Theorem~9.2 and Lemma~13.2]{BGJL}.

\subsection*{Acknowledgements}
During the preparation of this work the authors used Claude (Anthropic) in order to assist in finding and proving the results and to draft the text and the figures. After using
this tool, the authors reviewed and edited the content as needed and take full responsibility for the content of the publication.

\end{document}